\documentclass[reqno,11pt]{amsart}
\usepackage{mathrsfs}
\usepackage{amsmath,amssymb,amsthm,amscd}
\usepackage{graphicx}
\usepackage{xcolor}
\usepackage{txfonts}
\usepackage[abbrev]{amsrefs}
\definecolor{db}{RGB}{23,20,119}
\definecolor{dg}{RGB}{2,101,15}
\definecolor{plum}{rgb}{0.56, 0.27, 0.52}

\newcommand{\tr}{{\rm tr}}
\newcommand{\ddbar}{\sqrt{-1}\, \partial\bar{\partial}}

\newcommand{\R}{\mathbb R}
\newcommand{\C}{\mathbb C}

\newtheorem{remark}{Remark}

\newtheorem{theorem}{Theorem}[section]
\newtheorem{proposition}{Proposition}[section]
\newtheorem{lemma}{Lemma}[section]
\newtheorem{cor}{Corollary}[section]

\title[Continuous right-hand side]{Second order estimates for complex Monge--Amp\`ere equations with continuous right-hand side on compact K\"ahler manifolds}

\author{Reza Seyyedali}

\address {School of Mathematics, Institute for Research in Fundamental Sciences (IPM), P.O. Box: 19395-5746, Tehran, Iran}
\email{rseyyedali@ipm.ir}
\address{Department of Mathematics, New Uzbekistan University, Tashkent,  Uzbekistan}
\email{r.seyyedali@newuu.uz}

\subjclass[2020]{Primary 32W20; Secondary 35J96, 53C55}

\date{December 25, 2026}

\begin{document}

\begin{abstract}
Let $(M,\omega)$ be a compact K\"ahler manifold of dimension $n\geq2$, and let $\varphi$ be the solution of $(\omega+\ddbar\varphi)^n=e^F\omega^n$ with $\sup_M\varphi=0$, where $\int_Me^F\omega^n=\int_M\omega^n$. We prove that $\varphi\in W^{2,p}$ for every $p<\infty$ if $F$ is continuous. In particular, the gradient of $\varphi$ is bounded for every continuous $F$. If $F$ is only bounded, we prove a $W^{2,p}$ estimate when $\sup|F|\leq\epsilon(p,n)$, where $\epsilon(p,n)$ is explicit and depends only on $p$ and $n$. More generally, it suffices that the distance in $L^{\infty}$ of $F$ to some continuous function is at most $\frac{1}{3}\epsilon(p,n)$. The proofs use a parabolic flow, the maximum principle and integration by parts. The same method gives different proofs of two known estimates: the uniform equivalence of $\omega+\ddbar\varphi$ and $\omega$ when the modulus of continuity of $F$ satisfies the Dini condition, which is contained in a recent theorem of Miao and Shen (\cite{MS}), and the $C^{2,\alpha}$ estimate of Li, Wang and Zheng (\cite{LWZ}) for H\"older continuous $F$. Finally, for $n\geq3$ we give examples of bounded functions $F$ for which $\varphi$ is not Lipschitz continuous; such examples are also given in a recent paper of Jin, Liu and Zhang (\cite{JLZ}).
\end{abstract}

\maketitle

\section{Introduction}\label{sect:intro}

Let $(M,\omega)$ be a compact connected K\"ahler manifold of complex dimension $n\geq2$, let $V=\int_M\omega^n$, and let $F$ be a bounded measurable function on $M$ with $\int_Me^F\omega^n=V$. We consider the equation
\begin{equation}\label{eq:MA}
\omega_{\varphi}^n=(\omega+\ddbar\varphi)^n=e^F\omega^n,\quad\sup_M\varphi=0.
\end{equation}
A solution is a continuous $\omega$-plurisubharmonic function $\varphi$ which satisfies \eqref{eq:MA} in the sense of Bedford and Taylor (\cite{BT}), and $\sup|F|$ denotes the essential supremum if $F$ is not continuous. In \cite{Y}, Yau proves that \eqref{eq:MA} has a unique smooth solution if $F$ is smooth. In \cite{Ko} and \cite{Ko2}, Ko{\l}odziej proves that \eqref{eq:MA} has a unique continuous $\omega$-plurisubharmonic solution if $F$ is bounded. In \cite{CH}, Chen and He prove that $\tr_{\omega}\omega_{\varphi}$ is bounded if $F\in W^{1,p}$ for some $p>2n$. In \cite{CC}, Chen and Cheng prove that $\nabla\varphi\in L^p$ for every $p<\infty$ if $F$ is continuous, and that $\nabla\varphi$ is bounded if the modulus of continuity $\varpi$ of $F$ satisfies $\int_0^1\varpi(r)^2\frac{dr}{r}<\infty$. They ask whether $F\in C^{\alpha}$ implies $\varphi\in C^{2,\alpha}$. In \cite{LWZ}, Li, Wang and Zheng give an affirmative answer to this question. In \cite{MS}, Miao and Shen prove that $\varphi\in C^2(M)$ if $\varpi$ satisfies the Dini condition $\int_0^1\varpi(r)\frac{dr}{r}<\infty$.

The main new results of this note are estimates for the second derivatives of $\varphi$ in two cases which are not covered by these theorems. In the first case, $F$ is continuous, and there is no condition on its modulus of continuity. We prove that $\varphi\in W^{2,p}(M)$ for every $p<\infty$ (Theorem \ref{thm:w2p}). In particular, $\varphi\in C^{1,\beta}(M)$ for every $\beta<1$, and $\nabla\varphi$ is bounded for every continuous $F$. In the second case, $F$ is only bounded, and $\sup|F|$ is small. We prove that $\varphi\in W^{2,p}(M)$ if $\sup|F|\leq\epsilon(p,n)$, where the threshold $\epsilon(p,n)$ is explicit and depends only on $p$ and $n$ (Theorem \ref{thm:small}). In \cite{CX}, Cheng and Xu prove this with a threshold which depends on $(M,\omega)$. The independence of the metric is essential here. It allows us to replace $\omega$ by the metric of a smooth solution, and it gives a common generalization of the two results: it suffices that the distance in $L^{\infty}$ of $F$ to some continuous function is at most $\frac{1}{3}\epsilon(p,n)$ (Theorem \ref{thm:near}).

For the real Monge--Amp\`ere equation, the corresponding interior estimates are due to Caffarelli (\cite{Ca}): strictly convex solutions of $\det D^2u=f$ are in $W^{2,p}_{loc}$ for every $p<\infty$ if $f$ is positive and continuous, and in $C^{2,\alpha}_{loc}$ if $f\in C^{\alpha}$.

Our method also gives different proofs of two known theorems for \eqref{eq:MA}: the bounds $C^{-1}\omega\leq\omega_{\varphi}\leq C\omega$ under the Dini condition, which are contained in the theorem of Miao and Shen (Theorem \ref{thm:c11}), and the $C^{2,\alpha}$ estimate of Li, Wang and Zheng (Corollary \ref{cor:holder}).

\subsection{Main results}
To state the results, let $d$ be the distance function of $\omega$. A modulus of continuity of $F$ is a continuous non-decreasing function $\varpi:[0,\infty)\to[0,\infty)$ with $\varpi(0)=0$ and
\[|F(x)-F(y)|\leq\varpi(d(x,y))\quad\text{for }x,y\in M.\]
Every continuous function on $M$ has a concave modulus of continuity, and we always assume that $\varpi$ is concave. Since $\int_M(e^F-1)\omega^n=0$, a continuous $F$ vanishes at some point, hence $\|F\|_{\infty}\leq\varpi(\mathrm{diam}\,M)$. We nevertheless write a bound $\Lambda$ for $\|F\|_{\infty}$ in the statements, since the constants depend on it in a different way. All norms are taken with respect to $\omega$, we put $\|a\|_{\infty}=\sup_M|a|$ for a bounded function $a$, and $\tr_{\omega}\omega_{\varphi}=n+\Delta\varphi$, where $\Delta$ is the Laplacian of $\omega$. If $\varphi$ is not smooth, $\Delta\varphi$ is taken in the sense of distributions. Then $\tr_{\omega}\omega_{\varphi}$ is a positive measure, and $\tr_{\omega}\omega_{\varphi}\in L^p(M)$ means that it has a density in $L^p(M)$. Since $\omega_{\varphi}\geq0$, a bound on $\tr_{\omega}\omega_{\varphi}$ is equivalent to a bound on $\ddbar\varphi$. Our first main result is the following.

\begin{theorem}\label{thm:w2p}
Suppose that $F$ is continuous. Let $\Lambda\geq\|F\|_{\infty}$ and let $\varpi$ be a concave modulus of continuity of $F$. Then for every $p<\infty$,
\[\|\tr_{\omega}\omega_{\varphi}\|_{L^p(M)}\leq C,\]
where $C$ depends only on $(M,\omega)$, $p$, $\Lambda$ and $\varpi$. Consequently, $\varphi\in W^{2,p}(M)$ for every $p<\infty$ and $\varphi\in C^{1,\beta}(M)$ for every $\beta<1$, with the corresponding estimates.
\end{theorem}

In \cite{CC}*{Theorem 1.1}, Chen and Cheng prove under the same assumption on $F$ that $\nabla\varphi\in L^p(M)$ for every $p<\infty$. Theorem \ref{thm:w2p} gives the same statement for the second derivatives. Moreover, it gives a bound for $\sup|\nabla\varphi|$ for every continuous $F$, without the condition $\int_0^1\varpi(r)^2\frac{dr}{r}<\infty$ of \cite{CC}.

Note that the estimate of Theorem \ref{thm:w2p} does not hold with $p=\infty$. Indeed, by \cite{MS}*{Theorem 1.2}, there is no bound for $\sup_M\tr_{\omega}\omega_{\varphi}$ in terms of $(M,\omega)$, $\Lambda$ and $\varpi$ if $\varpi$ does not satisfy the Dini condition \eqref{eq:dini} below. For such moduli, our proof gives an explicit bound for the $L^p$ norms as $p\to\infty$. For instance, if $\varpi(r)=K(\log\frac{1}{r})^{-s}$ for small $r$, then $\|\tr_{\omega}\omega_{\varphi}\|_{L^p(M)}$ is at most $C\exp(Cp^{\frac{1}{s}-1})$ for $0<s<1$ and at most $Cp^C$ for $s=1$, where $C$ does not depend on $p$ (Proposition \ref{prop:growth}).

If $\varpi$ satisfies the Dini condition, then the trace is bounded.

\begin{theorem}\label{thm:c11}
Suppose that $F$ has a concave modulus of continuity $\varpi$ which satisfies the Dini condition
\begin{equation}\label{eq:dini}
\int_0^1\varpi(r)\,\frac{dr}{r}<\infty,
\end{equation}
and let $\Lambda\geq\|F\|_{\infty}$. Then
\[C^{-1}\omega\leq\omega_{\varphi}\leq C\omega,\]
where $C$ depends only on $(M,\omega)$, $\Lambda$ and $\varpi$.
\end{theorem}

Theorem \ref{thm:c11} is contained in a recent theorem of Miao and Shen. In \cite{MS}, they prove that under the Dini condition \eqref{eq:dini} the solution is of class $C^2$, and that its real Hessian is bounded in terms of $(M,\omega)$, $\Lambda$ and $\varpi$; their theorem holds on compact almost Hermitian manifolds (\cite{MS}*{Theorem 1.1 and Corollary 7.3}). Moreover, they prove that the Dini condition is necessary: on every compact K\"ahler manifold and for every continuous concave modulus $\varpi$ which does not satisfy \eqref{eq:dini}, there are smooth functions $F_N$ with modulus of continuity $\varpi$ and with bounded $\sup|F_N|$, for which $\sup_M\tr_{\omega}\omega_{\varphi_N}\to\infty$ (\cite{MS}*{Theorem 1.2}). They write the equation with a factor $e^b$ instead of the normalization of $F$. This makes no difference, since $|b|\leq\sup|F|$. The new part here is the proof. Their proof is elliptic, whereas we deduce Theorem \ref{thm:c11} from the integral estimate which gives Theorem \ref{thm:w2p} and a parabolic Moser iteration.

Note that \eqref{eq:dini} holds for $\varpi(r)=Kr^{\alpha}$ with $0<\alpha\leq1$, and it holds if $\varpi(r)=K(\log\frac{1}{r})^{-s}$ for small $r$, with $s>1$. If $\varpi$ satisfies the stronger condition
\begin{equation}\label{eq:sqrtdini}
\int_0^1\sqrt{\varpi(r)}\,\frac{dr}{r}<\infty,
\end{equation}
which corresponds to $s>2$, then the proof of Theorem \ref{thm:c11} is simpler: the bound for the trace follows from the maximum principle, and the integral estimates are not needed (Proposition \ref{prop:sqrt}). In the H\"older case, this bound and the theorem of Li, Li and Zhang (\cite{LLZ}) for solutions in $C^{1,\beta}$ give the following.

\begin{cor}\label{cor:holder}
Suppose that $F\in C^{\alpha}(M)$ for some $0<\alpha<1$. Then $\varphi\in C^{2,\alpha}(M)$ and $\|\varphi\|_{C^{2,\alpha}(M)}\leq C$, where $C$ depends only on $(M,\omega)$, $\alpha$ and $\|F\|_{C^{\alpha}(M)}$.
\end{cor}

This is the theorem of Li, Wang and Zheng (\cite{LWZ}*{Theorem 1.1}). The proof given here is different, see below. For a modulus which satisfies \eqref{eq:dini}, we have $\varphi\in C^2(M)$ by \cite{MS}*{Theorem 1.1}, c.f. Remark \ref{rem:kovats}.

Our second main result does not assume any continuity of $F$. It is the analogue of the estimate of Caffarelli for $\det D^2u=f$ with $|f-1|\leq\epsilon(p)$ (\cite{Ca}*{Theorem 1}).

\begin{theorem}\label{thm:small}
Let $2\leq p<\infty$ and let $\epsilon(p,n)=\min\big\{\frac{1}{9p},\frac{1}{676(n-1)^2}\big\}$.
\begin{enumerate}
\item If $\sup_M|F|\leq\epsilon(p,n)$, then $\|\tr_{\omega}\omega_{\varphi}\|_{L^p(M)}\leq C$, where $C$ depends only on $(M,\omega)$ and $p$.
\item If the bisectional curvature of $\omega$ is non-negative and $\sup_M|F|\leq\epsilon\leq\frac{1}{9p}$, then
\[\int_M(\tr_{\omega}\omega_{\varphi})^p\,\omega_{\varphi}^n\leq(1+8p^2\epsilon^2)\,n^pV.\]
\end{enumerate}
\end{theorem}

If the threshold is allowed to depend on $(M,\omega)$, then $(1)$ is due to Cheng and Xu (\cite{CX}*{Corollary 1.1}). In their interior estimate \cite{CX}*{Theorem 1.4}, the threshold for the density depends only on $p$ and $n$, but it is assumed that the solution is close in $C^0$ to a smooth strictly plurisubharmonic function, and this closeness depends on the derivatives of that function. The new part in $(1)$ is that there is no such assumption, and that the threshold is explicit and depends only on $p$ and $n$. In $(2)$, the threshold and the factor $1+8p^2\epsilon^2$ do not depend on $n$ and on $(M,\omega)$. Part $(2)$ applies to flat tori, to $\mathbb{P}^n$ with the Fubini--Study metric and to $(\mathbb{P}^1)^n$ with the product metric, and it also gives a global estimate for the real Monge--Amp\`ere equation on the torus (Remark \ref{rem:real}).

The dependence of the threshold on $p$ is optimal, up to a constant which depends on $n$. More precisely, on every flat torus and for every large $p$, there is a bounded function $F$ with $\sup|F|\leq C_n/p$ and $\tr_{\omega}\omega_{\varphi}\notin L^p(M)$ (Proposition \ref{prop:sharpp}).

Theorems \ref{thm:w2p} and \ref{thm:small} $(1)$ have the following common generalization.

\begin{theorem}\label{thm:near}
Let $2\leq p<\infty$, let $\epsilon(p,n)$ be as in Theorem \ref{thm:small}, and let $F_1$ be a continuous function on $M$ with $\sup_M|F-F_1|\leq\frac{1}{3}\epsilon(p,n)$. Let $\Lambda\geq\|F\|_{\infty}$ and let $\varpi$ be a concave modulus of continuity of $F_1$. Then
\[\|\tr_{\omega}\omega_{\varphi}\|_{L^p(M)}\leq C,\]
where $C$ depends only on $(M,\omega)$, $p$, $\Lambda$ and $\varpi$.
\end{theorem}

For $F_1=F$ this is Theorem \ref{thm:w2p}, and for $F_1=0$ it is Theorem \ref{thm:small} $(1)$, up to the factor $\frac{1}{3}$. The hypothesis holds, for instance, if the oscillation of $F$ on all balls of some fixed radius is at most $\frac{1}{3}\epsilon(p,n)$ (Remark \ref{rem:threshold}). The proof is short. We apply Theorem \ref{thm:small} $(1)$ to the metric $\omega_{\psi}$ of a smooth solution $\psi$ whose volume form is close to $e^F\omega^n$. This is possible since $\epsilon(p,n)$ does not depend on the metric. We also give a direct proof of Theorem \ref{thm:w2p}, since its main step is needed for Theorem \ref{thm:c11} and for the bounds of Proposition \ref{prop:growth}.

For bounded $F$ we also prove a $C^{1,\beta}$ estimate, whose threshold does not depend on the dimension. If $\sup|F|<\frac{\log2}{81}$, then $\varphi\in C^{1,\beta}(M)$ for an explicit $\beta>0$ which depends only on $\sup|F|$ (Proposition \ref{prop:c1small}). The proof uses the maximum principle and an interpolation lemma of \cite{LWZ}. This is related to the other part of the question of Chen and Cheng in \cite{CC}, whether $\varphi\in C^{1,\alpha}$ for some $\alpha>0$ when $F$ is only bounded. In \cite{JLZ}, Jin, Liu and Zhang answer this question. For $n=2$ they prove that $\varphi\in C^{1,\theta}(M)$, where $\theta>0$ and the estimate depend only on $(M,\omega)$ and $\sup|F|$. For $n\geq3$ they prove that $\varphi\in C^{0,2/n}(M)$, and that for every $\alpha>\frac{2}{n}$ there is a bounded $F$ with $\varphi\notin C^{0,\alpha}(M)$ (\cite{JLZ}*{Theorem 1.3}). Hence, for $n\geq3$, a condition on $\sup|F|$ is necessary in Proposition \ref{prop:c1small}. In Remark \ref{rem:bounded}, we relate the general case to an estimate for the trace along the flow $\partial_t\Phi=\log(\omega_{\Phi}^n/\omega^n)$ which starts at $\varphi$.

Finally, in Propositions \ref{prop:cone} and \ref{prop:global}, we give, on every compact K\"ahler manifold of dimension $n\geq3$, a bounded function $F$ which is smooth away from one point and whose solution is not Lipschitz continuous. Near this point, the solution is given by a plurisubharmonic function on $\C^n$ which is homogeneous with respect to dilations with different weights in different directions, and which is singular only at the origin. The examples of \cite{JLZ}*{Section 7.1} are of the same type. For $n=2$ our examples belong to $C^{1,\beta}$, where $\beta>0$ can be arbitrarily small. Hence the exponent $\theta$ of \cite{JLZ} cannot be chosen independently of $\sup|F|$ (Corollary \ref{cor:examples}).

\subsection{Strategy of the proofs}

In order to prove these theorems we use the flow of Cao (\cite{Cao}),
\begin{equation}\label{eq:flowintro}
\partial_t\Phi=\log\frac{\omega_{\Phi}^n}{\omega^n}-\hat{F},\quad\Phi(0)=\varphi,
\end{equation}
where $F$ is smooth and $\hat{F}$ is a regularization of $F$. The function $U=\partial_t\Phi$ satisfies the heat equation of the metric $\omega_{\Phi}$, and $U(0)=F-\hat{F}$. Therefore $|U|\leq\sup|F-\hat{F}|$, and $\Phi(T)$ differs from $\varphi$ by at most $T\sup|F-\hat{F}|$. If $\hat{F}$ is the regularization of $F$ at scale $\sqrt{T}$, then $\Phi(T)$ is an approximation of $\varphi$ with error $T\varpi(\sqrt{T})$, and $T\Delta\hat{F}$ is of order $\varpi(\sqrt{T})$. Note that for the solutions of the elliptic equations with right-hand side $\hat{F}$, the error estimate $\epsilon^{1+\alpha}(1+|\log\epsilon|)$ with $\epsilon=\sqrt{T}$ is one of the main steps of \cite{LWZ}, c.f. \cite{LWZ}*{Proposition 3.3}.

The first step is a comparison lemma (Lemma \ref{lem:comparison}). Let $\chi$ be a K\"ahler potential which is close to $\Phi$ in $C^0$ and whose volume form is close to $e^{\hat{F}}\omega^n$. Let $w_{\Phi}=e^{-B_0\Phi}\tr_{\omega}\omega_{\Phi}$, where $-B_0\leq0$ is a lower bound for the bisectional curvature of $\omega$. Then $\sup w_{\Phi(T)}$ is bounded by $(1+\eta)\sup w_{\chi}$, up to an explicit factor. The proof is the maximum principle for $t\log w_{\Phi}-b(\Phi-\chi)$. It uses the identity
\[(\partial_t-\Delta_{\Phi})(\Phi-\chi)=\sum_i(\mu_i-1-\log\mu_i)+\log\frac{\omega_{\chi}^n}{\omega^n}-\hat{F},\]
where $\mu_1,\dots,\mu_n$ are the eigenvalues of $\omega_{\chi}$ with respect to $\omega_{\Phi}$. The sum is non-negative, and it is large at the points where $\tr_{\omega}\omega_{\Phi}$ is large compared to $\tr_{\omega}\omega_{\chi}$. With $\chi=0$ the lemma bounds the trace at positive times. Applying it to the regularizations at consecutive scales $T$ and $T/4$, we get that the supremum of $w$ increases at most by the factor $\exp(C\varpi(\sqrt{T})^{1/2}+CT)$ from one scale to the next. Under \eqref{eq:sqrtdini} these factors have a finite product, which proves Theorem \ref{thm:c11} in this case. For continuous $F$ we get a bound which grows more slowly than any negative power of $T$ (Corollary \ref{cor:delta}).

The second step is an integral estimate along \eqref{eq:flowintro} (Proposition \ref{prop:Lp}): the integral $\int_M(\tr_{\omega}\omega_{\Phi})^p\omega_{\Phi}^n$ is almost constant in time. In its time derivative, $U$ and $\hat{F}$ enter only through their first derivatives, and the weighted space-time $L^2$ norm of $\nabla U$ is controlled by $\sup|U|^2$, through the equation for $U^2$. More precisely, the integrals of $(1+4p^2U^2)(\tr_{\omega}\omega_{\Phi})^p$ and of $(1-4p^2U^2)(\tr_{\omega}\omega_{\Phi})^p$ with respect to $\omega_{\Phi}^n$ are almost non-increasing and almost non-decreasing in time, respectively. Since the trace is bounded at a fixed positive time by the first step, this proves Theorem \ref{thm:w2p}, and with $\hat{F}=0$ it proves Theorem \ref{thm:small}. We do not know a corresponding argument for the elliptic equation, c.f. Remark \ref{rem:linear}. The curvature of $\omega$ enters in this step, and it is controlled by the first step.

The third step is the proof of Theorem \ref{thm:c11} under the Dini condition. Since only first derivatives of $\hat{F}$ enter the integral estimate, for the regularization at scale $\sqrt{T}$ its error is of second order in $\varpi(\sqrt{T})$, with a factor $p^2$ (Lemma \ref{lem:close}). Hence the integrals of the $p$-th powers of the traces of $\omega_{\varphi}$ and of $\omega_{\Phi(T)}$ are comparable as long as $p\,\varpi(\sqrt{T})$ and $p^2\sqrt{T}$ are small. On the other hand, the supremum of the trace at time $T$ is bounded by the power $\frac{p}{p-n}$ of the supremum over $[\frac{T}{2},T]$ of its $L^p$ norms, up to the factor $(Cp/T)^{(n+1)/(p-n)}$ (Lemma \ref{lem:moser}). The proof is a parabolic Moser iteration as in the proof of \cite{LWZ}*{Proposition 3.12}, and it only uses the Sobolev inequality of $\omega$. Let $\sqrt{T_p}$ be the largest scale at which these conditions hold for the exponent $2p$. Then the $L^{2p}$ norm of $\tr_{\omega}\omega_{\varphi}$ is bounded by the power $\frac{p}{p-n}$ of its $L^p$ norm, up to the factor $(Cp/T_p)^{C/p}$. Along the sequence $p_j=2^{j+1}n$, these factors have a finite product if and only if \eqref{eq:dini} holds (c.f. the end of Section \ref{sect:dini}), and the $L^{p_j}$ norms converge to the supremum of $\tr_{\omega}\omega_{\varphi}$.

\subsection{Comparison with other proofs}
The proof of Li, Wang and Zheng in \cite{LWZ} is different. It uses the gradient estimate of Chen and Cheng (\cite{CC}), uniform estimates for the Green's functions and the Sobolev constants of the metrics $\omega_{\varphi}$, an auxiliary parabolic equation with weighted energy estimates and parabolic Moser iteration, and the local theorem of Li, Li and Zhang (\cite{LLZ}). The proofs in this note also use an auxiliary parabolic equation. For Theorems \ref{thm:w2p} and \ref{thm:small}, and for Theorem \ref{thm:c11} under \eqref{eq:sqrtdini}, it is used only through the maximum principle and integration by parts, together with the $C^0$ estimate of Yau and, for Theorem \ref{thm:small} $(2)$, the convergence of the flow as $t\to\infty$ (\cite{Cao}). For Theorem \ref{thm:c11} under the Dini condition we use, in addition, a parabolic Moser iteration as in \cite{LWZ}, with the Sobolev inequality of $\omega$ in place of the uniform Sobolev inequality for the metrics $\omega_{\Phi}$ (\cite{GPSS}). The gradient estimate and the Green's functions are not used in this note. In Corollary \ref{cor:holder} we use the local theorem of Li, Li and Zhang as well, but we apply it to a potential whose Laplacian is already bounded.

We do not know whether, in the proof of Theorem \ref{thm:c11} in this note, the Moser iteration can be avoided when $\varpi$ satisfies \eqref{eq:dini} and not \eqref{eq:sqrtdini}. Note that the proof of \cite{MS} does not use it: there the scales are compared through the largest eigenvalue of the real Hessian, by the maximum principle (\cite{MS}*{Section 1.2}).

The outline of the note is as follows: In Section \ref{sect:prelim}, we fix the notation and recall the formula of Yau, the flow and the regularization of $F$. In Section \ref{sect:comparison}, we prove the comparison lemma, and Theorem \ref{thm:c11} under the condition \eqref{eq:sqrtdini}. Section \ref{sect:integral} is devoted to the integral estimate and to the proofs of Theorems \ref{thm:w2p}, \ref{thm:small} and \ref{thm:near}. We prove Theorem \ref{thm:c11} and the bounds for the $L^p$ norms in Section \ref{sect:dini}. In the last section, we consider bounded right-hand sides. We prove the $C^{1,\beta}$ estimate, and we give the examples and their consequences.

\medskip
\noindent\textbf{Acknowledgements:} I used the AI assistant Claude (Fable 5.2, Anthropic) in the preparation of this paper. I used Claude  for the typesetting and the notation of this note, for a search of the literature, I also used Claude  to expedite the proofs of Proposition \ref{prop:cone} and Proposition \ref{prop:global}. Claude was also used to review a draft of the paper  and   
for identifying and correcting minor errors and in filling minor gaps. I emphasize that the main results and their proofs, the overall structure of the paper and the vast majority of the examples are my own work, with some help from Claude in expediting calculations. I have checked all of the mathematics and the references, and I take full responsibility for the content of the paper.

\section{Preliminaries}\label{sect:prelim}

\subsection{Notation}
Let $d\mu=V^{-1}\omega^n$. For a smooth function $\psi$ on $M$ with $\omega_{\psi}=\omega+\ddbar\psi>0$, we put
\[f_{\psi}=\frac{\omega_{\psi}^n}{\omega^n},\quad\nu_{\psi}=\tr_{\omega}\omega_{\psi}=n+\Delta\psi,\quad q_{\psi}=\tr_{\omega_{\psi}}\omega,\quad d\mu_{\psi}=f_{\psi}\,d\mu.\]
In local coordinates with $\omega=\sqrt{-1}g_{i\bar{j}}dz_i\wedge d\bar{z}_j$, we have $\Delta a=g^{i\bar{j}}a_{i\bar{j}}$, and for real functions $a$ and $b$ we put $\langle\nabla a,\nabla b\rangle=\mathrm{Re}(g^{i\bar{j}}a_ib_{\bar{j}})$ and $|\nabla a|^2=\langle\nabla a,\nabla a\rangle$. We denote by $\Delta_{\psi}$, $\langle\nabla a,\nabla b\rangle_{\psi}$ and $|\nabla a|_{\psi}$ the same objects for the metric $\omega_{\psi}$. With these conventions,
\begin{equation}\label{eq:parts}
\int_Ma\,\Delta_{\psi} b\,d\mu_{\psi}=-\int_M\langle\nabla a,\nabla b\rangle_{\psi}\,d\mu_{\psi},\quad\Delta_{\psi}(a^2)=2a\Delta_{\psi} a+2|\nabla a|_{\psi}^2,
\end{equation}
and the same holds for $\omega$ and $d\mu$. Note that $\int_Md\mu_{\psi}=1$. If $\lambda_1,\dots,\lambda_n$ are the eigenvalues of $\omega_{\psi}$ with respect to $\omega$, then $\nu_{\psi}=\sum_i\lambda_i$, $q_{\psi}=\sum_i\lambda_i^{-1}$ and $f_{\psi}=\prod_i\lambda_i$. Hence
\begin{equation}\label{eq:algebra}
\nu_{\psi}\geq nf_{\psi}^{1/n},\quad q_{\psi}\leq\frac{n\,\nu_{\psi}^{n-1}}{f_{\psi}},\quad|\nabla a|^2\leq\nu_{\psi}|\nabla a|_{\psi}^2,\quad|\langle\nabla a,\nabla b\rangle|\leq\nu_{\psi}|\nabla a|_{\psi}|\nabla b|_{\psi}.
\end{equation}
We fix a constant $B_0\geq0$ such that the bisectional curvature of $\omega$ is bounded from below by $-B_0$, i.e. such that $R(\xi,\bar{\xi},\eta,\bar{\eta})\geq-B_0|\xi|^2|\eta|^2$ for all vectors $\xi$ and $\eta$ of type $(1,0)$, where $R$ is the curvature tensor of $\omega$. We put
\[w_{\psi}=e^{-B_0\psi}\nu_{\psi}.\]
If the bisectional curvature of $\omega$ is non-negative, we take $B_0=0$, and then $w_{\psi}=\nu_{\psi}$. We omit the index $\psi$ when it is clear from the context.

\begin{lemma}\label{lem:yau}
Let $\psi$ be a smooth function with $\omega_{\psi}>0$. Then
\begin{equation}\label{eq:yau}
\Delta_{\psi} \nu=\Delta\log f+\mathcal{G}+\mathcal{E},
\end{equation}
where $\mathcal{G}\geq\nu^{-1}|\nabla\nu|_{\psi}^2$ and $\mathcal{E}\geq-B_0\nu q$. If the bisectional curvature of $\omega$ is non-negative, then $\mathcal{E}\geq0$. Consequently,
\begin{equation}\label{eq:logtrace}
\Delta_{\psi}\log\nu\geq\frac{\Delta\log f}{\nu}-B_0q.
\end{equation}
\end{lemma}

\begin{proof}
This is the computation of Yau (\cite{Y}*{Section 2}), c.f. \cite{LWZ}*{Lemma 3.4}. At a given point, we choose normal coordinates for $\omega$ in which $\omega_{\psi}$ is diagonal with eigenvalues $\lambda_i$. Then
\[\Delta_{\psi} \nu=\Delta\log f+\sum_{i,j,k}\frac{|\psi_{i\bar{j}k}|^2}{\lambda_i\lambda_j}+\sum_{i,k}R_{i\bar{i}k\bar{k}}\Big(\frac{\lambda_i}{\lambda_k}-1\Big),\]
where $\psi_{i\bar{j}k}$ are covariant derivatives with respect to $\omega$ and $R_{i\bar{i}k\bar{k}}=-\partial_k\partial_{\bar{k}}g_{i\bar{i}}$ is the bisectional curvature of $\omega$ in the directions $\partial_i$ and $\partial_k$, with the sign for which it is positive for the Fubini--Study metric. Let $\mathcal{G}$ be the first sum and $\mathcal{E}$ the second one. The inequality $|\nabla\nu|_{\psi}^2\leq\nu\,\mathcal{G}$ follows from the Cauchy--Schwarz inequality, as in \cite{Y}. Since $R_{i\bar{i}k\bar{k}}=R_{k\bar{k}i\bar{i}}$, we have
\[\mathcal{E}=\sum_{i<k}R_{i\bar{i}k\bar{k}}\frac{(\lambda_i-\lambda_k)^2}{\lambda_i\lambda_k},\quad\sum_{i<k}\frac{(\lambda_i-\lambda_k)^2}{\lambda_i\lambda_k}=\nu q-n^2\leq\nu q,\]
which gives the lower bound for $\mathcal{E}$. Note that only the pairs with $i\neq k$ enter. Finally, \eqref{eq:logtrace} follows from $\Delta_{\psi}\log\nu=\nu^{-1}\Delta_{\psi} \nu-\nu^{-2}|\nabla\nu|_{\psi}^2$.
\end{proof}

\subsection{The flow}
Let $\hat{F}$ be a smooth function on $M$ and let $\phi_0$ be a smooth function with $\omega_{\phi_0}>0$. By the theorem of Cao (\cite{Cao}), the equation
\begin{equation}\label{eq:MAheat}
\partial_t\Phi=\log f_{\Phi}-\hat{F},\quad\Phi(0)=\phi_0,
\end{equation}
has a unique smooth solution on $M\times[0,\infty)$ with $\omega_{\Phi(t)}>0$. Indeed, $\Phi-\phi_0$ solves the equation considered in \cite{Cao} for the metric $\omega_{\phi_0}$, with zero initial value. Note that $\hat{F}$ does not depend on $t$. We put
\[U=\partial_t\Phi,\quad\mathcal{P}=\partial_t-\Delta_{\Phi},\]
and $\nu$, $q$, $f$, $w$ and $\mu_{\Phi}$ refer to $\Phi(t)$.

\begin{lemma}\label{lem:flow}
Let $\Phi$ be the solution of \eqref{eq:MAheat} and let $\epsilon_0=\|\log f_{\phi_0}-\hat{F}\|_{\infty}$. Then
\begin{enumerate}
\item $\mathcal{P} U=0$, $\log f=U+\hat{F}$, $|U|\leq\epsilon_0$ and $|\Phi(t)-\phi_0|\leq t\epsilon_0$;
\item $\partial_t\nu=\Delta U$ and $\partial_t(d\mu_{\Phi})=\Delta_{\Phi} U\,d\mu_{\Phi}$;
\item $\mathcal{P}\log w\leq\Gamma$, where
\[\Gamma=\Gamma_{\epsilon_0,\hat{F}}:=B_0(n+\epsilon_0)+\frac{1}{n}\,e^{(\|\hat{F}\|_{\infty}+\epsilon_0)/n}\,\|\Delta\hat{F}\|_{\infty}.\]
\end{enumerate}
\end{lemma}

\begin{proof}
We have $\partial_t\log f=\Delta_{\Phi}\partial_t\Phi$, and $\hat{F}$ does not depend on $t$. Hence $\partial_tU=\Delta_{\Phi} U$ and $\partial_t(d\mu_{\Phi})=\Delta_{\Phi} U\,d\mu_{\Phi}$. Since $U(0)=\log f_{\phi_0}-\hat{F}$, the maximum principle gives $|U|\leq\epsilon_0$, and then $|\Phi(t)-\phi_0|\leq t\epsilon_0$. This proves $(1)$ and $(2)$. By $(2)$ and \eqref{eq:logtrace},
\[\mathcal{P}\log\nu=\frac{\Delta U}{\nu}-\Delta_{\Phi}\log\nu\leq\frac{\Delta U-\Delta\log f}{\nu}+B_0q=-\frac{\Delta\hat{F}}{\nu}+B_0q.\]
Moreover, $\Delta_{\Phi}\Phi=n-q$, hence $\mathcal{P}\Phi=U-n+q$. Therefore
\[\mathcal{P}\log w=\mathcal{P}\log\nu-B_0\mathcal{P}\Phi\leq-\frac{\Delta\hat{F}}{\nu}+B_0(n-U),\]
and $(3)$ follows, since $\nu\geq nf^{1/n}\geq ne^{-(\|\hat{F}\|_{\infty}+\epsilon_0)/n}$ by \eqref{eq:algebra} and $(1)$.
\end{proof}

\subsection{Regularization}
Let $P_t=e^{t\Delta}$ be the heat semigroup of $\omega$.

\begin{lemma}\label{lem:heat}
There is a constant $C_h\geq1$, which depends only on $(M,\omega)$, with the following properties. Let $F$ be a continuous function on $M$ with a concave modulus of continuity $\varpi$. Then for $0<t\leq1$,
\begin{equation}\label{eq:heat}
\begin{gathered}
\sup_M|P_tF-F|\leq C_h\varpi(\sqrt{t}),\\
\sup_M|\nabla P_tF|\leq\frac{C_h\varpi(\sqrt{t})}{\sqrt{t}},\quad\sup_M|\Delta P_tF|\leq\frac{C_h\varpi(\sqrt{t})}{t},
\end{gathered}
\end{equation}
and $\sup|P_tF|\leq\sup|F|$. Moreover, for every integer $k\geq1$ the function $F_k=\log P_{1/k}e^F$ is smooth, $\int_Me^{F_k}\omega^n=\int_Me^F\omega^n$, $\sup|F_k|\leq\sup|F|$, $F_k\to F$ uniformly, and $(2C_h+1)e^{2\sup|F|}\varpi$ is a modulus of continuity of $F_k$. If $F$ is only bounded, then $F_k$ is still smooth with $\int_Me^{F_k}\omega^n=\int_Me^F\omega^n$ and $\sup|F_k|\leq\sup|F|$, and $e^{F_k}\to e^F$ in $L^1(M)$.
\end{lemma}

\begin{proof}
Let $k_t(x,y)$ be the heat kernel of $\omega$ with respect to $d\mu$. It is positive and symmetric, $\int_Mk_t(x,y)\,d\mu(y)=1$, and the Gaussian bounds for $k_t$ and its derivatives give
\[\int_M\big(k_t+\sqrt{t}|\nabla_xk_t|+t|\Delta_xk_t|\big)(x,y)\,d(x,y)^{\sigma}\,d\mu(y)\leq Ct^{\sigma/2}\]
for $0<t\leq1$ and $\sigma\in\{0,1\}$, c.f. \cite{LWZ}*{Section 3.2}. Since $\varpi$ is concave and $\varpi(0)=0$, the function $\varpi(r)/r$ is non-increasing, hence $\varpi(r)\leq(1+r/\sqrt{t})\varpi(\sqrt{t})$ for $r\geq0$. Since $\int_M\nabla_xk_t(x,y)\,d\mu(y)=0$, we get
\begin{align*}
|\nabla P_tF(x)|&=\Big|\int_M\nabla_xk_t(x,y)\big(F(y)-F(x)\big)d\mu(y)\Big|\\
&\leq\varpi(\sqrt{t})\int_M|\nabla_xk_t|\Big(1+\frac{d(x,y)}{\sqrt{t}}\Big)d\mu(y),
\end{align*}
and the right-hand side is at most $C\varpi(\sqrt{t})/\sqrt{t}$. The same argument gives the other two estimates in \eqref{eq:heat}, and $\sup|P_tF|\leq\sup|F|$ since $k_t\geq0$.

Let $u$ be a continuous function with a concave modulus of continuity $\varpi_u$, and let $0<t\leq1$. If $d(x,y)\geq\sqrt{t}$, then $|P_tu(x)-P_tu(y)|\leq2\sup|P_tu-u|+\varpi_u(d(x,y))\leq(2C_h+1)\varpi_u(d(x,y))$. If $d(x,y)\leq\sqrt{t}$, then $|P_tu(x)-P_tu(y)|\leq\sqrt{2}\,d(x,y)\sup|\nabla P_tu|\leq\sqrt{2}\,C_h\varpi_u(d(x,y))$, since $\varpi_u(r)/r$ is non-increasing; the factor $\sqrt{2}$ comes from our normalization of $|\nabla a|$. Hence $(2C_h+1)\varpi_u$ is a modulus of continuity of $P_tu$. Let $\Lambda=\|F\|_{\infty}$. The function $e^F$ has the modulus of continuity $e^{\Lambda}\varpi$, and $e^{-\Lambda}\leq P_te^F\leq e^{\Lambda}$, since $P_t$ preserves positivity and constants. Since $|\log a-\log b|\leq e^{\Lambda}|a-b|$ for $a,b\geq e^{-\Lambda}$, we get the modulus of continuity of $F_k$. The other properties of $F_k$ follow from \eqref{eq:heat} for $e^F$ and from the fact that $P_t$ preserves the integral with respect to $d\mu$. If $F$ is only bounded, the last statement follows from the same properties of $P_t$, since the heat semigroup is strongly continuous on $L^1(M)$.
\end{proof}

\section{The comparison lemma and the bound on the trace}\label{sect:comparison}

Let $h(\mu)=\mu-1-\log\mu$ for $\mu>0$. Note that $h\geq0$ and that $h$ is decreasing on $(0,1]$.

\begin{lemma}\label{lem:h}
Let $0<\eta\leq1$ and $a\geq1+\eta$. Then $h(1/a)\geq\frac{2\eta}{9}\log a$.
\end{lemma}

\begin{proof}
Let $s=\log a$, so that $h(1/a)=e^{-s}-1+s$. For $0\leq s\leq1$, we have $e^{-s}-1+s\geq\frac{s^2}{2}-\frac{s^3}{6}\geq\frac{s^2}{3}$. For $s\geq1$, we have $e^{-s}-1+s\geq\frac{s}{3}$, since this holds at $s=1$ and the derivative of the left-hand side is $1-e^{-s}\geq\frac{1}{3}$. Hence $h(1/a)\geq\frac{s}{3}\min\{s,1\}$. Since $s\geq\log(1+\eta)\geq\eta\log2\geq\frac{2\eta}{3}$, the lemma follows.
\end{proof}

\begin{lemma}\label{lem:comparison}
Let $\hat{F}$ be a smooth function, let $\phi_0$ and $\chi$ be smooth functions with $\omega_{\phi_0}>0$ and $\omega_{\chi}>0$, and let $\Phi$ be the solution of \eqref{eq:MAheat}. Let $T>0$, and suppose that
\[|\Phi-\chi|\leq\bar{u}\ \text{ on }M\times[0,T],\quad\sup_M|\log f_{\chi}-\hat{F}|\leq\theta,\quad\sup_Mw_{\chi}\leq K.\]
Then for every $0<\eta\leq1$,
\begin{equation}\label{eq:comparison}
\sup_Mw_{\Phi(T)}\leq(1+\eta)\,K\exp\Big(B_0\bar{u}+\frac{18\,\bar{u}}{\eta T}+T\,\Gamma+\frac{9\,\theta}{\eta}\Big),
\end{equation}
where $\Gamma$ is the constant of Lemma \ref{lem:flow}.
\end{lemma}

\begin{proof}
Let $u=\Phi-\chi$, and let $\mu_1,\dots,\mu_n$ be the eigenvalues of $\omega_{\chi}$ with respect to $\omega_{\Phi}$. Then $\Delta_{\Phi} u=n-\sum_i\mu_i$ and $\log f_{\Phi}=\log f_{\chi}-\sum_i\log\mu_i$. Hence
\begin{equation}\label{eq:Pu}
\mathcal{P} u=\sum_ih(\mu_i)+\log f_{\chi}-\hat{F}\geq\sum_ih(\mu_i)-\theta.
\end{equation}
Let $K_{\eta}=(1+\eta)Ke^{B_0\bar{u}}$, $L=\log w-\log K_{\eta}$ and $b=\frac{9}{\eta}$, and consider the function
\[Q=t\,L-b\,u\quad\text{on }M\times[0,T].\]
By Lemma \ref{lem:flow} $(3)$ and \eqref{eq:Pu},
\begin{equation}\label{eq:PQ}
\mathcal{P} Q=L+t\,\mathcal{P}\log w-b\,\mathcal{P} u\leq L+t\,\Gamma-b\sum_ih(\mu_i)+b\,\theta.
\end{equation}
Let $(x_0,t_0)$ be a point where $Q$ attains its maximum on $M\times[0,T]$. We claim that
\begin{equation}\label{eq:Qmax}
Q(x_0,t_0)\leq T(T\,\Gamma+b\,\theta)+b\,\bar{u}.
\end{equation}
If $t_0=0$ or $L(x_0,t_0)\leq0$, then $Q(x_0,t_0)\leq-b\,u(x_0,t_0)\leq b\,\bar{u}$. Suppose that $t_0>0$ and $L(x_0,t_0)>0$. Then $\mathcal{P} Q\geq0$ at $(x_0,t_0)$. Moreover, at this point,
\[a:=\frac{\nu_{\Phi}}{\nu_{\chi}}=\frac{w_{\Phi}}{w_{\chi}}\,e^{B_0(\Phi-\chi)}\geq\frac{K_{\eta} e^L}{K}\,e^{-B_0\bar{u}}=(1+\eta)e^L\geq1+\eta.\]
Since $\omega_{\chi}\geq\mu_{\min}\omega_{\Phi}$, where $\mu_{\min}=\min_i\mu_i$, we have $\nu_{\chi}\geq\mu_{\min}\nu_{\Phi}$, i.e. $\mu_{\min}\leq1/a<1$. Since $h\geq0$ and $h$ is decreasing on $(0,1]$, Lemma \ref{lem:h} gives
\[\sum_ih(\mu_i)\geq h(1/a)\geq\frac{2\eta}{9}\log a\geq\frac{2\eta}{9}\,L.\]
Since $b\cdot\frac{2\eta}{9}=2$, \eqref{eq:PQ} gives $0\leq-L+t_0\Gamma+b\,\theta$ at $(x_0,t_0)$. Hence $L(x_0,t_0)\leq T\,\Gamma+b\,\theta$, and \eqref{eq:Qmax} follows. Therefore, for every $x\in M$,
\[T\,L(x,T)=Q(x,T)+b\,u(x,T)\leq T(T\,\Gamma+b\,\theta)+2b\,\bar{u},\]
which is \eqref{eq:comparison}.
\end{proof}

Note that \eqref{eq:comparison} does not depend on the trace of $\omega_{\phi_0}$. With $\chi=0$ and $\eta=1$, we have $f_{\chi}=1$ and $w_{\chi}=n$, and \eqref{eq:comparison} is a bound for the trace at positive times of the same type as in \cite{ST}. The gain is in the case that $\bar{u}$ is small compared to $T$ and $\theta$ is small: then $\eta$ can be taken small.

\begin{proposition}\label{prop:pointwise}
Suppose that $F$ is smooth, with a concave modulus of continuity $\varpi$, and let $\Lambda\geq\|F\|_{\infty}$. Let $\varphi$ be the solution of \eqref{eq:MA}. For $0<T\leq1$, let $\Phi_T$ be the solution of \eqref{eq:MAheat} with $\hat{F}=P_TF$ and $\Phi_T(0)=\varphi$. Then for $0<t\leq T\leq1$,
\begin{equation}\label{eq:pointwise}
\sup_M\tr_{\omega}\omega_{\Phi_T(t)}\leq C\exp\Big(C\int_{\sqrt{t}}^2\sqrt{\varpi(r)}\,\frac{dr}{r}\Big),
\end{equation}
where $C$ depends only on $(M,\omega)$ and $\Lambda$. Moreover,
\begin{equation}\label{eq:approx}
\sup_M|\Phi_T(t)-\varphi|\leq C_h\,t\,\varpi(\sqrt{T}),\quad\sup_M|\log f_{\Phi_T(t)}-F|\leq2C_h\varpi(\sqrt{T}).
\end{equation}
\end{proposition}

\begin{proof}
In this proof, $C$ and $C_i$ denote constants which depend only on $(M,\omega)$ and $\Lambda$. Replacing $\varpi$ by $\min\{\varpi,2\Lambda\}$, we may assume that $\varpi\leq2\Lambda$. We may also assume that $\varpi(r)>0$ for $r>0$, since otherwise $\varpi=0$ by concavity, hence $F=0$ and $\varphi=0$. By \cite{Y}, $\sup|\varphi|\leq C_0$. Let $\hat{F}_T=P_TF$ and $\epsilon_T=\sup|F-\hat{F}_T|$. By Lemma \ref{lem:heat}, $\epsilon_T\leq C_h\varpi(\sqrt{T})\leq2C_h\Lambda$, $\sup|\hat{F}_T|\leq\Lambda$ and $\sup|\Delta\hat{F}_T|\leq C_h\varpi(\sqrt{T})/T$. Since $f_{\varphi}=e^F$, Lemma \ref{lem:flow} $(1)$ gives $|\partial_t\Phi_T|\leq\epsilon_T$, $|\Phi_T(t)-\varphi|\leq t\epsilon_T$ and $\log f_{\Phi_T(t)}=\partial_t\Phi_T+\hat{F}_T$. This proves \eqref{eq:approx}. Moreover, the constant $\Gamma$ of Lemma \ref{lem:flow} for $\Phi_T$ satisfies
\begin{equation}\label{eq:GammaT}
\Gamma_T\leq C_1\Big(1+\frac{\varpi(\sqrt{T})}{T}\Big).
\end{equation}
Let $W(T)=\sup_Mw_{\Phi_T(T)}$.

\emph{Step 1.} We have $W(T)\leq C$ for $\frac{1}{4}\leq T\leq1$. Indeed, we apply Lemma \ref{lem:comparison} to $\Phi_T$ on $[0,T]$ with $\chi=0$ and $\eta=1$. Then $K=n$, $\theta=\sup|\hat{F}_T|\leq\Lambda$ and $\bar{u}=C_0+2C_h\Lambda$, and \eqref{eq:comparison} gives $W(T)\leq2n\exp(B_0\bar{u}+72\bar{u}+C_1(1+2\Lambda)+9\Lambda)$.

\emph{Step 2.} For $0<T\leq1$, we have
\begin{equation}\label{eq:step}
W(T/4)\leq W(T)\exp\Big(C_2\big(\sqrt{\varpi(\sqrt{T})}+T\big)\Big).
\end{equation}
We apply Lemma \ref{lem:comparison} to $\Phi=\Phi_{T/4}$ on the interval $[0,T/4]$, with $\chi=\Phi_T(T)$ and $K=W(T)$. By \eqref{eq:approx}, for $0\leq t\leq T/4$,
\[|\Phi_{T/4}(t)-\chi|\leq|\Phi_{T/4}(t)-\varphi|+|\varphi-\Phi_T(T)|\leq\tfrac{T}{4}\,\epsilon_{T/4}+T\,\epsilon_T\leq\tfrac{5}{4}C_hT\varpi(\sqrt{T})=:\bar{u},\]
\[\sup_M|\log f_{\chi}-\hat{F}_{T/4}|\leq\sup_M|\log f_{\chi}-F|+\epsilon_{T/4}\leq3C_h\varpi(\sqrt{T})=:\theta,\]
and $\frac{T}{4}\Gamma_{T/4}\leq C_1(T+\varpi(\sqrt{T}))$ by \eqref{eq:GammaT}. Hence \eqref{eq:comparison} on $[0,T/4]$ gives, for $0<\eta\leq1$,
\begin{align*}
\log W(T/4)\leq{}&\log W(T)+\eta+B_0\bar{u}+\frac{90\,C_h\varpi(\sqrt{T})}{\eta}\\
&+C_1\big(T+\varpi(\sqrt{T})\big)+\frac{27\,C_h\varpi(\sqrt{T})}{\eta}.
\end{align*}
We choose $\eta=\min\{1,\varpi(\sqrt{T})^{1/2}\}$. Since $\varpi\leq2\Lambda$, we have $\eta\leq\varpi(\sqrt{T})^{1/2}$, $\varpi(\sqrt{T})/\eta\leq(1+\sqrt{2\Lambda})\varpi(\sqrt{T})^{1/2}$ and $\varpi(\sqrt{T})\leq\sqrt{2\Lambda}\,\varpi(\sqrt{T})^{1/2}$, which gives \eqref{eq:step}.

\emph{Step 3.} For $0<T\leq1$, we have
\begin{equation}\label{eq:VT}
W(T)\leq C\exp\Big(C\int_{\sqrt{T}}^2\sqrt{\varpi(r)}\,\frac{dr}{r}\Big).
\end{equation}
Let $k\geq0$ be the integer with $T'=4^kT\in(\frac{1}{4},1]$. By Step 1 and \eqref{eq:step},
\[\log W(T)\leq C+C_2\sum_{j=0}^{k-1}\Big(\sqrt{\varpi(2^{-j}\sqrt{T'})}+4^{-j}T'\Big).\]
Since $\varpi$ is non-decreasing,
\[\sqrt{\varpi(r)}\leq\frac{1}{\log2}\int_r^{2r}\sqrt{\varpi(s)}\,\frac{ds}{s}\quad\text{for }r>0.\]
We apply this with $r=2^{-j}\sqrt{T'}$ for $0\leq j\leq k-1$. The corresponding intervals $[r,2r]$ have disjoint interiors and lie in $[2\sqrt{T},2]$, which gives \eqref{eq:VT}.

\emph{Step 4.} Let $0<t\leq T\leq1$ and $s=\min\{4t,1\}$. We apply Lemma \ref{lem:comparison} to $\Phi=\Phi_T$ on $[0,t]$, with $\chi=\Phi_s(s)$, $K=W(s)$ and $\eta=1$. By \eqref{eq:approx}, for $0\leq\tau\leq t$ we have $|\Phi_T(\tau)-\chi|\leq t\epsilon_T+s\epsilon_s\leq10C_h\Lambda t$, since $s\leq4t$, and $\sup|\log f_{\chi}-\hat{F}_T|\leq2\epsilon_s+\epsilon_T\leq6C_h\Lambda$. Moreover, $t\Gamma_T\leq C_1(1+2\Lambda)$ by \eqref{eq:GammaT}. Hence \eqref{eq:comparison} gives $\sup_Mw_{\Phi_T(t)}\leq CW(s)$. Since $\sqrt{s}\geq\sqrt{t}$, \eqref{eq:VT} gives the bound \eqref{eq:pointwise} for $w_{\Phi_T(t)}$. Finally, $\Phi_T(t)\leq\sup\varphi+t\epsilon_T\leq2C_h\Lambda$, hence $\tr_{\omega}\omega_{\Phi_T(t)}=e^{B_0\Phi_T(t)}w_{\Phi_T(t)}\leq Cw_{\Phi_T(t)}$.
\end{proof}

\begin{cor}\label{cor:delta}
Under the assumptions of Proposition \ref{prop:pointwise}, for every $\delta>0$,
\[\sup_M\tr_{\omega}\omega_{\Phi_T(t)}\leq C_{\delta}\,t^{-\delta}\quad\text{for }0<t\leq T\leq1,\]
where $C_{\delta}$ depends only on $(M,\omega)$, $\Lambda$, $\varpi$ and $\delta$.
\end{cor}

\begin{proof}
Let $C$ be the constant in \eqref{eq:pointwise}. Since $\varpi(r)\to0$ as $r\to0$, there is $r_{\delta}\in(0,1]$ such that $C\sqrt{\varpi(r)}\leq2\delta$ for $r\leq r_{\delta}$. Hence $C\int_{\sqrt{t}}^2\sqrt{\varpi(r)}\frac{dr}{r}\leq\delta\log\frac{1}{t}+C\sqrt{2\Lambda}\log\frac{2}{r_{\delta}}$, where we assume $\varpi\leq2\Lambda$ as before.
\end{proof}

\begin{proposition}\label{prop:sqrt}
Suppose that $F$ has a concave modulus of continuity $\varpi$ which satisfies \eqref{eq:sqrtdini}, and let $\Lambda\geq\|F\|_{\infty}$. Then $C^{-1}\omega\leq\omega_{\varphi}\leq C\omega$, where $C$ depends only on $(M,\omega)$, $\Lambda$ and $\varpi$. More precisely,
\[\tr_{\omega}\omega_{\varphi}\leq C'\exp\Big(C'\int_0^1\sqrt{\varpi(r)}\,\frac{dr}{r}\Big),\]
where $C'$ depends only on $(M,\omega)$ and $\Lambda$.
\end{proposition}

\begin{proof}
Suppose first that $F$ is smooth, and assume $\varpi\leq2\Lambda$, so that $\int_1^2\sqrt{\varpi(r)}\frac{dr}{r}\leq\sqrt{2\Lambda}\log2$. By Proposition \ref{prop:pointwise} with $t=T$, we have $n+\Delta\Phi_T(T)\leq C$ for $0<T\leq1$, where $C=C'\exp(C'\int_0^1\sqrt{\varpi(r)}\frac{dr}{r})$ and $C'$ depends only on $(M,\omega)$ and $\Lambda$. By \eqref{eq:approx}, $\Phi_T(T)\to\varphi$ uniformly as $T\to0$. Hence $n+\Delta\varphi\leq C$ in the sense of distributions, and therefore pointwise, since $\varphi$ is smooth. This gives $\omega_{\varphi}\leq C\omega$. Since the product of the eigenvalues of $\omega_{\varphi}$ with respect to $\omega$ is $e^F\geq e^{-\Lambda}$, we also get $\omega_{\varphi}\geq e^{-\Lambda}C^{-(n-1)}\omega$.

In general, let $F_k$ be the functions of Lemma \ref{lem:heat} and let $\varphi_k$ be the solution of \eqref{eq:MA} with $F_k$ in place of $F$. The functions $F_k$ are smooth, $\sup|F_k|\leq\Lambda$, and they have the common modulus of continuity $(2C_h+1)e^{2\Lambda}\varpi$, which satisfies \eqref{eq:sqrtdini}. Hence $C^{-1}\omega\leq\omega_{\varphi_k}\leq C\omega$ with $C$ independent of $k$. Since $e^{F_k}\to e^F$ uniformly, the stability theorem of Ko{\l}odziej (\cite{Ko2}) gives $\varphi_k\to\varphi$ uniformly. Therefore $\omega_{\varphi_k}\to\omega_{\varphi}$ in the sense of currents, and the inequalities hold for $\omega_{\varphi}$. The explicit bound for $\tr_{\omega}\omega_{\varphi}$ follows in the same way, since the factor $(2C_h+1)^{1/2}e^{\Lambda}$ which comes from the modulus of continuity of $F_k$ is absorbed by $C'$.
\end{proof}

\begin{proof}[Proof of Corollary \ref{cor:holder}]
Let $F\in C^{\alpha}(M)$. Then $F$ has a concave modulus of continuity $\varpi(r)=Kr^{\alpha}$, where $K$ is bounded by a multiple of $\|F\|_{C^{\alpha}(M)}$, and $\varpi$ satisfies \eqref{eq:sqrtdini}. By Proposition \ref{prop:sqrt}, $\Delta\varphi$ is bounded. Hence, by the $L^p$ estimates for $\Delta$ and the Sobolev embedding, $\|\varphi\|_{C^{1,\beta}(M)}\leq C_{\beta}$ for every $\beta<1$. In a coordinate ball $B$, let $\rho$ be a smooth function with $\omega=\ddbar\rho$. Then $u=\rho+\varphi$ is a plurisubharmonic function on $B$ which is bounded in $C^{1,\beta}(B)$ and solves
\[\det(u_{i\bar{j}})=e^F\det(g_{i\bar{j}}),\]
where the right-hand side is bounded from below by a positive constant and bounded in $C^{\alpha}(B)$. In \cite{LLZ}*{Theorem 1.2}, Li, Li and Zhang prove that such a solution is bounded in $C^{2,\alpha}$ on every smaller ball, provided that $\beta>1-\frac{\alpha}{n(2+\alpha)-1}$. Covering $M$ by finitely many such balls, we get $\|\varphi\|_{C^{2,\alpha}(M)}\leq C$.
\end{proof}

\begin{remark}\label{rem:kovats}
Since $\Delta\varphi$ is bounded under the conclusion of Theorem \ref{thm:c11}, one can also use the interior estimate of Wang (\cite{WY}*{Theorem 1.1}, in the version arXiv:1111.0902) in the proof of Corollary \ref{cor:holder}. It is an a priori estimate for $C^2$ solutions. Applied to the smooth approximations $\varphi_k$ of the proof of Proposition \ref{prop:sqrt}, it gives $\varphi\in C^{2,\beta}(M)$ for every $\beta<\alpha$.

Suppose now that \eqref{eq:dini} holds. Then $\varphi\in C^2(M)$ by \cite{MS}*{Theorem 1.1}. This can also be derived from the work of Kovats. Let $\varphi_k$ be as in the proof of Proposition \ref{prop:sqrt}. By Theorem \ref{thm:c11} and \cite{WY}*{Theorem 1.2}, in a coordinate ball the functions $u_k=\rho+\varphi_k$ solve equations $G(D^2u_k)=f_k$, where $G$ is concave and uniformly elliptic with ellipticity constants which do not depend on $k$, and where the functions $f_k=(e^{F_k}\det(g_{i\bar{j}}))^{1/n}$ have a common Dini modulus of continuity $\varpi_1$. In \cite{Kov}*{Theorem 3.1}, Kovats proves that the second derivatives of $C^2$ solutions of such equations have the modulus of continuity $t^{\bar{\alpha}}+\int_0^t\varpi_2(r)\frac{dr}{r}$ on smaller balls, where $\bar{\alpha}\in(0,1)$ depends only on $n$ and the ellipticity constants, if $\varpi_2$ is a Dini modulus of continuity of the right-hand side which satisfies the growth condition \cite{Kov}*{(14)}. This condition holds for
\[\varpi_2(t)=t^{\gamma}\Big(1+\sup_{t\leq s\leq1}s^{-\gamma}\varpi_1(s)\Big),\quad0<\gamma<\bar{\alpha}.\]
The theorem is stated without an explicit estimate, and the uniform estimate which is needed here has to be read off from its proof. We do not reproduce this argument, and we do not use it.
\end{remark}

\section{The integral estimate}\label{sect:integral}

Let $\hat{F}$ and $\phi_0$ be as in Section \ref{sect:prelim}, and let $\Phi$ be the solution of \eqref{eq:MAheat}. For $p\geq1$ and $t\geq0$ we put
\[Y_p(t)=\int_M\nu^p\,d\mu_{\Phi},\]
and for $p\geq2$ we put
\[N=\sup_M|\nabla\hat{F}|^2,\quad R(t)=\int_0^t\Big(N\,Y_{p-1}(s)+B_0\int_M\nu^pq\,d\mu_{\Phi}\Big)ds,\]
where the integral over $M$ is taken at time $s$. Note that $R=0$ if $\hat{F}$ is constant and the bisectional curvature of $\omega$ is non-negative. Note also that the second derivatives of $\hat{F}$ do not enter in $R$.

\begin{proposition}\label{prop:Lp}
Let $p\geq2$ and $\epsilon\geq\sup_M|\log f_{\phi_0}-\hat{F}|$, and suppose that $p\,\epsilon\leq\frac{1}{9}$. Then for every $t\geq0$,
\begin{equation}\label{eq:Lp}
|Y_p(t)-Y_p(0)|\leq4p^2\epsilon^2\,Y_p(0)+2p^2R(t).
\end{equation}
\end{proposition}

\begin{proof}
Let
\[D=\int_M\nu^{p-2}|\nabla\nu|_{\Phi}^2\,d\mu_{\Phi},\quad E=\int_M\nu^p|\nabla U|_{\Phi}^2\,d\mu_{\Phi},\quad\mathcal{N}=N\,Y_{p-1}+B_0\int_M\nu^pq\,d\mu_{\Phi},\]
so that $R(t)=\int_0^t\mathcal{N}\,ds$. Recall that $|U|\leq\epsilon$ and $\log f=U+\hat{F}$ by Lemma \ref{lem:flow}, and that $d\mu_{\Phi}=f\,d\mu$. By \eqref{eq:algebra} and the Cauchy--Schwarz inequality, for every bounded function $c$,
\begin{equation}\label{eq:CS}
\begin{gathered}
\Big|\int_Mc\,\nu^{p-2}\langle\nabla\nu,\nabla U\rangle d\mu_{\Phi}\Big|\leq\sup|c|\,(DE)^{1/2},\\
\Big|\int_Mc\,\nu^{p-1}\langle\nabla\nu,\nabla U\rangle_{\Phi} d\mu_{\Phi}\Big|\leq\sup|c|\,(DE)^{1/2},\\
\Big|\int_Mc\,\nu^{p-1}\langle\nabla\hat{F},\nabla U\rangle d\mu_{\Phi}\Big|\leq\sup|c|\,(N\,Y_{p-1}E)^{1/2},\quad\int_M\nu^{p-1}|\nabla U|^2d\mu_{\Phi}\leq E.
\end{gathered}
\end{equation}

\emph{Step 1: a bound for $D$.} We multiply \eqref{eq:yau} by $\nu^{p-1}$ and integrate with respect to $d\mu_{\Phi}$. By \eqref{eq:parts}, the left-hand side gives $-(p-1)D$. Since $\int_M\nu^{p-1}\mathcal{G}\,d\mu_{\Phi}\geq D$ and $\mathcal{E}\geq-B_0\nu q$, we get
\[p\,D\leq-\int_M\nu^{p-1}\Delta\log f\,d\mu_{\Phi}+B_0\int_M\nu^pq\,d\mu_{\Phi}.\]
Let $L=\int_M\nu^{p-1}|\nabla\log f|^2d\mu_{\Phi}$. We integrate by parts with respect to $d\mu$. Since $|\nabla\nu|\leq\nu^{1/2}|\nabla\nu|_{\Phi}$ by \eqref{eq:algebra}, we get
\begin{align*}
-\int_M\nu^{p-1}\Delta\log f\,d\mu_{\Phi}&=(p-1)\int_M\nu^{p-2}\langle\nabla\nu,\nabla\log f\rangle d\mu_{\Phi}+L\\
&\leq(p-1)(DL)^{1/2}+L,
\end{align*}
and the right-hand side is at most $\frac{p-1}{2}D+\frac{p+1}{2}L$.
Hence $\frac{p+1}{2}D\leq\frac{p+1}{2}L+B_0\int_M\nu^pq\,d\mu_{\Phi}$, and therefore $D\leq L+B_0\int_M\nu^pq\,d\mu_{\Phi}$, since $p\geq2$. Since $\nabla\log f=\nabla U+\nabla\hat{F}$, we have $L\leq2E+2N\,Y_{p-1}$ by \eqref{eq:CS}. Therefore
\begin{equation}\label{eq:Dbound}
D\leq2E+2\,\mathcal{N}.
\end{equation}

\emph{Step 2: weighted integrals.} For a real number $\lambda$ let
\[\sigma=1+\lambda U^2,\quad \mathcal{Y}_{\lambda}(t)=\int_M\sigma\,\nu^p\,d\mu_{\Phi}.\]
Since $\mathcal{P} U=0$, we have $\partial_t\sigma=2\lambda U\Delta_{\Phi} U$. Hence, by Lemma \ref{lem:flow} $(2)$,
\[\mathcal{Y}_{\lambda}'=\int_M(\sigma+2\lambda U)\,\nu^p\,\Delta_{\Phi} U\,d\mu_{\Phi}+p\int_M\sigma\,\nu^{p-1}\Delta U\,d\mu_{\Phi}.\]
We integrate by parts, with \eqref{eq:parts} in the first integral and with respect to $d\mu$ in the second one. Since $\nabla(\sigma+2\lambda U)=2\lambda(1+U)\nabla U$ and $\nabla(\sigma f)=f\big((\sigma+2\lambda U)\nabla U+\sigma\nabla\hat{F}\big)$, we get
\begin{equation}\label{eq:Ylambda}
\mathcal{Y}_{\lambda}'+2\lambda\int_M(1+U)\,\nu^p|\nabla U|_{\Phi}^2\,d\mu_{\Phi}=\mathcal{R}_{\lambda},
\end{equation}
where
\begin{align*}
\mathcal{R}_{\lambda}={}&-p\int_M(\sigma+2\lambda U)\,\nu^{p-1}\langle\nabla\nu,\nabla U\rangle_{\Phi} d\mu_{\Phi}-p(p-1)\int_M\sigma\,\nu^{p-2}\langle\nabla\nu,\nabla U\rangle d\mu_{\Phi}\\
&-p\int_M(\sigma+2\lambda U)\,\nu^{p-1}|\nabla U|^2d\mu_{\Phi}-p\int_M\sigma\,\nu^{p-1}\langle\nabla\hat{F},\nabla U\rangle d\mu_{\Phi}.
\end{align*}
Note that the curvature of $\omega$ and the second derivatives of $\hat{F}$ do not enter here. For $\lambda=0$, \eqref{eq:Ylambda} is a formula for $Y_p'$ in which $U$ and $\hat{F}$ enter only through their first derivatives.

\emph{Step 3: conclusion.} Let $\lambda=\pm4p^2$. Since $|U|\leq\epsilon$ and $p\,\epsilon\leq\frac{1}{9}$, we have $|\sigma|\leq1+4p^2\epsilon^2\leq\frac{85}{81}$ and $|2\lambda U|\leq8p^2\epsilon\leq\frac{8}{9}p$. Hence, by \eqref{eq:CS} and since $p\leq\frac{p^2}{2}$,
\begin{align*}
|\mathcal{R}_{\lambda}|&\leq p^2\Big(\frac{85}{81}+\frac{8}{9}\Big)(DE)^{1/2}+p^2\Big(\frac{85}{162}+\frac{8}{9}\Big)E+\frac{85}{162}\,p^2(\mathcal{N}E)^{1/2}\\
&\leq p^2\Big(2(DE)^{1/2}+\frac{3}{2}E+(\mathcal{N}E)^{1/2}\Big).
\end{align*}
By \eqref{eq:Dbound}, $(DE)^{1/2}\leq\sqrt{2}\big(E+(\mathcal{N}E)^{1/2}\big)\leq\frac{3}{2}\big(E+(\mathcal{N}E)^{1/2}\big)$. Since $4(\mathcal{N}E)^{1/2}\leq2E+2\,\mathcal{N}$, we get
\[|\mathcal{R}_{\lambda}|\leq p^2\Big(\frac{13}{2}E+2\,\mathcal{N}\Big).\]
On the other hand, $\epsilon\leq\frac{1}{18}$, hence $8p^2\int_M(1+U)\nu^p|\nabla U|_{\Phi}^2\,d\mu_{\Phi}\geq\frac{68}{9}p^2E=\frac{13}{2}p^2E+\frac{19}{18}p^2E$. Therefore \eqref{eq:Ylambda} gives
\[\mathcal{Y}_{4p^2}'+\frac{19}{18}\,p^2E\leq2p^2\,\mathcal{N},\quad \mathcal{Y}_{-4p^2}'\geq-2p^2\,\mathcal{N}.\]
Moreover, $Y_p\leq \mathcal{Y}_{4p^2}\leq(1+4p^2\epsilon^2)Y_p$ and $(1-4p^2\epsilon^2)Y_p\leq \mathcal{Y}_{-4p^2}\leq Y_p$. Integrating over $[0,t]$, we get
\[Y_p(t)\leq(1+4p^2\epsilon^2)\,Y_p(0)+2p^2R(t),\quad Y_p(t)\geq(1-4p^2\epsilon^2)\,Y_p(0)-2p^2R(t),\]
which is \eqref{eq:Lp}. Note that the inequality for $\mathcal{Y}_{4p^2}'$ also bounds the weighted space-time $L^2$ norm of $\nabla U$. Indeed, integrating it over $[0,t]$ and using the lower bound for $Y_p(t)$, we get
\[\frac{19}{18}\,p^2\int_0^tE\,ds\leq \mathcal{Y}_{4p^2}(0)-\mathcal{Y}_{4p^2}(t)+2p^2R(t)\leq8p^2\epsilon^2\,Y_p(0)+4p^2R(t).\]
Hence $\int_0^tE\,ds\leq8\epsilon^2\,Y_p(0)+4R(t)$.
\end{proof}

\begin{lemma}\label{lem:smalltrace}
For $\epsilon>0$ let
\[b(\epsilon)=\frac{1}{\log4}\min_{0<\eta\leq1}\Big(\log(1+\eta)+\frac{81\,\epsilon}{\eta}\Big).\]
Suppose that $F$ is smooth and $\sup|F|\leq\epsilon\leq\Lambda$. Let $\Phi$ be the solution of \eqref{eq:MAheat} with $\hat{F}=0$ and $\Phi(0)=\varphi$. Then
\[\sup_M\tr_{\omega}\omega_{\Phi(t)}\leq C\,t^{-b(\epsilon)}\quad\text{for }0<t\leq1,\]
where $C$ depends only on $(M,\omega)$ and $\Lambda$. Moreover, $b(\epsilon)\leq13\sqrt{\epsilon}$ if $\epsilon\leq\frac{1}{81}$, and $b(\epsilon)<1$ if and only if $\epsilon<\frac{\log2}{81}$.
\end{lemma}

\begin{proof}
We argue as in the proof of Proposition \ref{prop:pointwise}. By \cite{Y}, $\sup|\varphi|\leq C_0$, where $C_0$ depends only on $(M,\omega)$ and $\Lambda$. By Lemma \ref{lem:flow}, $|U|\leq\epsilon$, $|\Phi(t)-\varphi|\leq t\epsilon$, $\log f_{\Phi(t)}=U(t)$ and $\Gamma\leq B_0(n+\epsilon)$. Let $W(T)=\sup_Mw_{\Phi(T)}$. For $\frac{1}{4}\leq T\leq1$, Lemma \ref{lem:comparison} with $\chi=0$, $\eta=1$, $K=n$, $\theta=0$ and $\bar{u}=C_0+\Lambda$ gives $W(T)\leq C$. For $0<T\leq1$, we apply Lemma \ref{lem:comparison} on $[0,T/4]$ with $\chi=\Phi(T)$ and $K=W(T)$. Then $|\Phi(t)-\chi|\leq T\epsilon$ for $0\leq t\leq T/4$, and $\sup|\log f_{\chi}|=\sup|U(T)|\leq\epsilon$. Since $B_0\bar{u}+\frac{T}{4}\Gamma\leq CT$ for $\bar{u}=T\epsilon$, \eqref{eq:comparison} with $\theta=\epsilon$ gives, for $0<\eta\leq1$,
\[\log W(T/4)\leq\log W(T)+\log(1+\eta)+\frac{72\,\epsilon}{\eta}+\frac{9\,\epsilon}{\eta}+CT.\]
We choose $\eta$ such that the minimum in the definition of $b(\epsilon)$ is attained. Then $\log W(T/4)\leq\log W(T)+b(\epsilon)\log4+CT$. Let $k\geq0$ be the integer with $4^kT\in(\frac{1}{4},1]$. Then $k\leq\log\frac{1}{T}/\log4$, hence $\log W(T)\leq C+k\,b(\epsilon)\log4\leq C+b(\epsilon)\log\frac{1}{T}$. Since $\Phi(t)\leq\Lambda$, we have $\tr_{\omega}\omega_{\Phi(t)}\leq e^{B_0\Lambda}w_{\Phi(t)}$, and the estimate follows.

If $\epsilon\leq\frac{1}{81}$, we take $\eta=9\sqrt{\epsilon}\leq1$. Since $\log(1+\eta)\leq\eta$, we get $b(\epsilon)\leq18\sqrt{\epsilon}/\log4\leq13\sqrt{\epsilon}$. If $\epsilon<\frac{\log2}{81}$, then $\eta=1$ gives $b(\epsilon)<1$. If $\epsilon\geq\frac{\log2}{81}$, then
\[\log(1+\eta)+\frac{81\,\epsilon}{\eta}\geq\log(1+\eta)+\frac{\log2}{\eta}\geq\log4\quad\text{for }0<\eta\leq1,\]
since the function in the middle is equal to $\log4$ at $\eta=1$, and it is decreasing on $(0,1]$, because $\frac{\eta^2}{1+\eta}\leq\frac{1}{2}<\log2$. Hence $b(\epsilon)\geq1$.
\end{proof}

The next lemma is the form in which Proposition \ref{prop:Lp} is used.

\begin{lemma}\label{lem:close}
Let $\Phi$, $p$ and $\epsilon$ be as in Proposition \ref{prop:Lp}, so that $p\geq2$ and $p\,\epsilon\leq\frac{1}{9}$, and let $T>0$. Suppose that $\nu\geq c_0$ on $M\times[0,T]$ and $q\leq Q\,t^{-1/2}$ on $M\times(0,T]$, where $c_0>0$ and $Q\geq0$ are constants, and that
\begin{equation}\label{eq:smallness}
p^2\Big(4\epsilon^2+\frac{2N\,T}{c_0}+4B_0Q\sqrt{T}\Big)\leq\frac{1}{4}.
\end{equation}
Then
\begin{equation}\label{eq:close}
\sup_{0\leq t\leq T}Y_p(t)\leq\frac{4}{3}\,Y_p(0),\quad Y_p(0)\leq\frac{3}{2}\,Y_p(T).
\end{equation}
Moreover, under the assumptions of Proposition \ref{prop:pointwise} there is a constant $C_a\geq1$, which depends only on $(M,\omega)$, $\Lambda$ and $\varpi$, such that \eqref{eq:close} holds for $\Phi=\Phi_T$ whenever $0<T\leq1$, $p\geq2$ and
\begin{equation}\label{eq:scaleT}
p\,C_h\varpi(\sqrt{T})\leq\frac{1}{9},\quad p^2C_a\big(\varpi(\sqrt{T})^2+\sqrt{T}\big)\leq\frac{1}{4}.
\end{equation}
\end{lemma}

\begin{proof}
Let $\bar{Y}=\sup_{[0,T]}Y_p$. Since $\nu\geq c_0$, we have $Y_{p-1}\leq c_0^{-1}Y_p$, and $\int_M\nu^pq\,d\mu_{\Phi}\leq Q\,s^{-1/2}\,Y_p$ at time $s\in(0,T]$. Hence $R(t)\leq(c_0^{-1}N\,T+2B_0Q\sqrt{T})\,\bar{Y}$ for $0\leq t\leq T$. Since $Y_p(0)\leq\bar{Y}$, \eqref{eq:Lp} and \eqref{eq:smallness} give $|Y_p(t)-Y_p(0)|\leq\frac{1}{4}\bar{Y}$ for $0\leq t\leq T$. Therefore $\bar{Y}\leq Y_p(0)+\frac{1}{4}\bar{Y}$, i.e. $\bar{Y}\leq\frac{4}{3}Y_p(0)$, and then $Y_p(0)\leq Y_p(T)+\frac{1}{4}\bar{Y}\leq Y_p(T)+\frac{1}{3}Y_p(0)$. This proves \eqref{eq:close}.

Let $\Phi=\Phi_T$ with $0<T\leq1$, and suppose that $p\,C_h\varpi(\sqrt{T})\leq\frac{1}{9}$. By Lemma \ref{lem:heat}, we can take $\epsilon=C_h\varpi(\sqrt{T})$ in Proposition \ref{prop:Lp}, and $N\,T\leq C_h^2\varpi(\sqrt{T})^2$. Since $\epsilon\leq\frac{1}{18}$ and $\sup|P_TF|\leq\Lambda$, Lemma \ref{lem:flow} gives $e^{-\Lambda-1}\leq f\leq e^{\Lambda+1}$. Hence, by \eqref{eq:algebra}, $\nu\geq c_0=ne^{-(\Lambda+1)/n}$ and $q\leq ne^{\Lambda+1}\nu^{n-1}$, and Corollary \ref{cor:delta} with $\delta=\frac{1}{2(n-1)}$ gives $q\leq Q\,t^{-1/2}$ on $M\times(0,T]$, where $Q$ depends only on $(M,\omega)$, $\Lambda$ and $\varpi$. Therefore the left-hand side of \eqref{eq:smallness} is at most $p^2C_a(\varpi(\sqrt{T})^2+\sqrt{T})$, where $C_a=(4+2c_0^{-1})C_h^2+4B_0Q$.
\end{proof}

\begin{proof}[Proof of Theorem \ref{thm:small}]
Suppose first that $F$ is smooth, and let $\Phi$ be the solution of \eqref{eq:MAheat} with $\hat{F}=0$ and $\Phi(0)=\varphi$. In the case of $(1)$ we put $\epsilon=\epsilon(p,n)$. Then $\sup|\log f_{\phi_0}-\hat{F}|=\sup|F|\leq\epsilon$, $N=0$, and $Y_p(0)=V^{-1}\int_M(\tr_{\omega}\omega_{\varphi})^p\omega_{\varphi}^n$.

$(2)$ Since $B_0=0$, we have $R=0$, and Proposition \ref{prop:Lp} gives $(1-4p^2\epsilon^2)Y_p(0)\leq Y_p(t)$ for every $t\geq0$. By \cite{Cao}, as $t\to\infty$ the functions $\Phi(t)-\int_M\Phi(t)\,d\mu$ converge smoothly to a function $\Phi_{\infty}$ with $\omega_{\Phi_{\infty}}^n=e^c\omega^n$ for a constant $c$. Since $\int_M\omega_{\Phi_{\infty}}^n=V$, we have $c=0$, and $\Phi_{\infty}$ is constant by the uniqueness for \eqref{eq:MA}. Hence $\nu\to n$ and $f\to1$ uniformly, and $Y_p(t)\to n^p$. Since $p^2\epsilon^2\leq\frac{1}{81}$, we get $Y_p(0)\leq(1-4p^2\epsilon^2)^{-1}n^p\leq(1+8p^2\epsilon^2)n^p$.

$(1)$ We have $\epsilon\leq\frac{1}{676(n-1)^2}$, hence $b(\epsilon)\leq13\sqrt{\epsilon}\leq\frac{1}{2(n-1)}$ by Lemma \ref{lem:smalltrace}. This lemma and \eqref{eq:algebra} give $q\leq ne^{\epsilon} \nu^{n-1}\leq Q\,t^{-1/2}$ on $M\times(0,1]$, where $Q$ depends only on $(M,\omega)$. Let $T_1\in(0,1]$ be such that $4p^2B_0Q\sqrt{T_1}\leq\frac{1}{6}$. Since $N=0$ and $4p^2\epsilon^2\leq\frac{4}{81}$, the condition \eqref{eq:smallness} holds for $T=T_1$, with $c_0=ne^{-\epsilon/n}$; note that $\nu\geq ne^{-\epsilon/n}$ by \eqref{eq:algebra}. By Lemmas \ref{lem:close} and \ref{lem:smalltrace},
\[Y_p(0)\leq\frac{3}{2}\,Y_p(T_1)\leq\frac{3}{2}\sup_M\big(\tr_{\omega}\omega_{\Phi(T_1)}\big)^p\leq C,\]
where $C$ depends only on $(M,\omega)$ and $p$. Since $d\mu\leq e^{\epsilon} d\mu_{\varphi}$, this proves $(1)$.

In general, let $F_k=\log P_{1/k}e^F$ be as in Lemma \ref{lem:heat} and let $\varphi_k$ be the corresponding solutions. Then $F_k$ is smooth, $\sup|F_k|\leq\epsilon$, $\int_Me^{F_k}\omega^n=V$, and $e^{F_k}\to e^F$ in $L^1(M)$. By the stability theorem of Ko{\l}odziej (\cite{Ko2}), $\varphi_k\to\varphi$ uniformly. By the smooth case, $\tr_{\omega}\omega_{\varphi_k}$ is bounded in $L^p(M)$ independently of $k$, under the assumptions of $(1)$ and under those of $(2)$; in the second case we use $d\mu\leq e^{\epsilon} d\mu_{\varphi_k}$. Hence $\tr_{\omega}\omega_{\varphi_k}\to\tr_{\omega}\omega_{\varphi}$ weakly in $L^p$, which gives $(1)$. After passing to a subsequence, $e^{F_k}\to e^F$ almost everywhere, hence $e^{F_k/p}\tr_{\omega}\omega_{\varphi_k}\to e^{F/p}\tr_{\omega}\omega_{\varphi}$ weakly in $L^p$, and $(2)$ follows from the lower semicontinuity of the norm.
\end{proof}

\begin{proof}[Proof of Theorem \ref{thm:w2p}]
We may assume that $p\geq2$. Suppose first that $F$ is smooth, and let $\Phi_T$ be as in Proposition \ref{prop:pointwise}. We choose $T=T(p)\in(0,1]$ such that \eqref{eq:scaleT} holds; it depends only on $(M,\omega)$, $\Lambda$, $\varpi$ and $p$. Let $Y_p(t)=\int_M\nu^p\,d\mu_{\Phi}$ for $\Phi=\Phi_T$. By Lemma \ref{lem:close} and Proposition \ref{prop:pointwise},
\[Y_p(0)\leq\frac{3}{2}\,Y_p(T)\leq\frac{3}{2}\sup_M\big(\tr_{\omega}\omega_{\Phi_T(T)}\big)^p\leq C,\]
where $C$ depends only on $(M,\omega)$, $\Lambda$, $\varpi$ and $p$. Since $Y_p(0)=\int_M(\tr_{\omega}\omega_{\varphi})^pd\mu_{\varphi}$ and $d\mu\leq e^{\Lambda} d\mu_{\varphi}$, we get $\int_M(\tr_{\omega}\omega_{\varphi})^pd\mu\leq e^{\Lambda} Y_p(0)\leq C$.

In general, let $F_k$ and $\varphi_k$ be as in the proof of Proposition \ref{prop:sqrt}. The functions $F_k$ have a common modulus of continuity and $\sup|F_k|\leq\Lambda$. Hence $\tr_{\omega}\omega_{\varphi_k}$ is bounded in $L^p$, independently of $k$. Since $\varphi_k\to\varphi$ uniformly, $\tr_{\omega}\omega_{\varphi_k}$ converges weakly in $L^p$ to $\tr_{\omega}\omega_{\varphi}$, which gives the estimate for $\varphi$. Finally, $\Delta\varphi=\tr_{\omega}\omega_{\varphi}-n$, and the $L^p$ estimates for $\Delta$ and the Sobolev embedding give the bounds in $W^{2,p}(M)$ and in $C^{1,\beta}(M)$.
\end{proof}

\begin{proof}[Proof of Theorem \ref{thm:near}]
We first describe how the constant in Theorem \ref{thm:small} $(1)$ depends on the metric. In Lemmas \ref{lem:comparison}, \ref{lem:smalltrace} and \ref{lem:close}, Proposition \ref{prop:Lp} and the proof of Theorem \ref{thm:small} $(1)$, the metric enters only through $n$, $V$, the constant $B_0$ and a bound for $\sup|\varphi|$. If $F$ is not smooth, then $\sup|\varphi_k|\leq\sup|\varphi|+1$ for large $k$, since $\varphi_k\to\varphi$ uniformly. Hence the constant $C$ in Theorem \ref{thm:small} $(1)$ depends only on $n$, $p$, $V$, $B_0$ and a bound for $\sup|\varphi|$.

In the rest of the proof, $C$ denotes constants which depend only on $(M,\omega)$, $p$, $\Lambda$ and $\varpi$. Let $\epsilon=\epsilon(p,n)$, and let $c$ be the constant with $\int_Me^{F_1+c}\omega^n=V$. Since $\int_Me^F\omega^n=V$ and $\sup|F-F_1|\leq\frac{\epsilon}{3}$, we have $|c|\leq\frac{\epsilon}{3}$. Hence the function $\tilde{F}=F_1+c$ satisfies $\sup|F-\tilde{F}|\leq\frac{2\epsilon}{3}$ and $\|\tilde{F}\|_{\infty}\leq\Lambda+1$, and $\varpi$ is a modulus of continuity of $\tilde{F}$. Let $F_k=\log P_{1/k}e^{\tilde{F}}$. By \eqref{eq:heat} for $e^{\tilde{F}}$, as in the proof of Lemma \ref{lem:heat}, we have
\[\sup|F_k-\tilde{F}|\leq C_he^{2(\Lambda+1)}\varpi(k^{-1/2}).\]
We fix $k$ such that the right-hand side is at most $\frac{\epsilon}{3}$; it depends only on $(M,\omega)$, $p$, $\Lambda$ and $\varpi$. Then $F_k$ is smooth, $\int_Me^{F_k}\omega^n=V$ and $\sup|F-F_k|\leq\epsilon$.

Let $\psi$ be the smooth solution of $\omega_{\psi}^n=e^{F_k}\omega^n$ with $\sup_M\psi=0$. Since $k$ is fixed, $F_k$ is bounded in $C^j(M)$ for every $j$, by a constant which depends only on $j$, $k$, $(M,\omega)$ and $\Lambda$. By the estimates of Yau (\cite{Y}), the same holds for $\psi$, and $C^{-1}\omega\leq\omega_{\psi}\leq C\omega$. In particular, the bisectional curvature of $\omega_{\psi}$ is bounded from below by $-C$. The function $\varphi'=\varphi-\psi-\sup_M(\varphi-\psi)$ satisfies
\[(\omega_{\psi}+\ddbar\varphi')^n=\omega_{\varphi}^n=e^{F-F_k}\omega_{\psi}^n,\quad\sup_M\varphi'=0,\]
and $\sup|\varphi'|\leq C$, since $\varphi$ and $\psi$ are bounded by the $C^0$ estimate (\cite{Y}, \cite{Ko}). Moreover, $\int_Me^{F-F_k}\omega_{\psi}^n=V=\int_M\omega_{\psi}^n$ and $\sup|F-F_k|\leq\epsilon(p,n)$. Since $\epsilon(p,n)$ does not depend on the metric, Theorem \ref{thm:small} $(1)$ applies on $(M,\omega_{\psi})$, and it gives
\[\int_M(\tr_{\omega_{\psi}}\omega_{\varphi})^p\,\omega_{\psi}^n\leq C.\]
Since $\omega_{\psi}\leq C\omega$ and $\omega_{\varphi}\geq0$, we have $\tr_{\omega}\omega_{\varphi}\leq C\,\tr_{\omega_{\psi}}\omega_{\varphi}$, and $\omega^n\leq C\omega_{\psi}^n$. This proves the theorem.
\end{proof}

\begin{remark}\label{rem:bisect}
The curvature of $\omega$ enters the pointwise and integral identities only through the constant $B_0$; the constants $C_0$ and $C_h$, and the Sobolev constant which is used in Section \ref{sect:dini}, also depend on the geometry of $\omega$. If the bisectional curvature of $\omega$ is non-negative, then $B_0=0$, $w=\nu$, and the terms $B_0\bar{u}$ in \eqref{eq:comparison} and $B_0\int_M\nu^pq\,d\mu_{\Phi}$ in $R$ vanish. In this case the condition \eqref{eq:smallness} does not contain $Q$, so that the direct proof of Theorem \ref{thm:w2p} does not use Corollary \ref{cor:delta}; it only uses Proposition \ref{prop:Lp} and the bound $\sup_Mw_{\Phi_T(T)}\leq Ce^{C/T}$ at a fixed time $T=T(p)$, which follows from Lemma \ref{lem:comparison} with $\chi=0$ and $\eta=1$, as in Step 1 of the proof of Proposition \ref{prop:pointwise}. In general, the term $B_0\int_M\nu^pq\,d\mu_{\Phi}$ is of higher order in $\nu$, since $q$ is only bounded by $\nu^{n-1}$, and this is the reason why the bound $\nu\leq C_{\delta} t^{-\delta}$ with $\delta<\frac{1}{n-1}$ is needed.
\end{remark}

\begin{remark}\label{rem:linear}
Let $\omega$ be flat and let $\varphi$ be small in $C^2$, so that $\tr_{\omega}\omega_{\varphi}=n+\Delta\varphi$ and $F=\Delta\varphi$ up to terms of second order. Then
\[\int_M(\tr_{\omega}\omega_{\varphi})^p\omega_{\varphi}^n=n^pV\Big(1+\frac{p(p+2n-1)}{2n^2}\int_MF^2\,d\mu\Big)\]
up to terms of third order. Hence the right-hand side of Theorem \ref{thm:small} $(2)$ has the form given by the linearization. Note also that $\int_M(\tr_{\omega}\omega_{\varphi})^p\omega_{\varphi}^n\geq n^pV$ for every $F$, by \eqref{eq:algebra} and the inequality of Jensen. In Proposition \ref{prop:Lp}, the factor $p^2\epsilon^2$ comes from the weights $1\pm4p^2U^2$, i.e. from the fact that the weighted space-time integral of $|\nabla U|_{\Phi}^2$ is controlled by the square of $\sup|U|$. For the elliptic equation we do not know an analogue of this, since the integral identity for $\tr_{\omega}\omega_{\varphi}$ contains $\nabla F$.
\end{remark}

\begin{remark}\label{rem:real}
Let $u$ be a smooth function on $\R^n$ which is periodic with respect to $\mathbb{Z}^n$, with $I+D^2u>0$, and let $2\leq p<\infty$. Suppose that $|\log\det(I+D^2u)|\leq\epsilon\leq\frac{1}{9p}$. Then
\[\int_{[0,1]^n}\Big(n+\sum_iu_{ii}\Big)^p\det(I+D^2u)\,dx\leq(1+8p^2\epsilon^2)\,n^p,\]
where $u_{ij}$ are the second derivatives of $u$.
Indeed, let $M=\C^n/(\mathbb{Z}^n+\sqrt{-1}\,\mathbb{Z}^n)$ with $\omega=\sqrt{-1}\sum_idz_i\wedge d\bar{z}_i$, and let $\varphi(z)=4u(\mathrm{Re}\,z)$. Then $\varphi_{i\bar{j}}=u_{ij}$, so that $\tr_{\omega}\omega_{\varphi}=n+\sum_iu_{ii}$ and $\omega_{\varphi}^n=\det(I+D^2u)\,\omega^n$, and Theorem \ref{thm:small} $(2)$ applies to $\varphi-\sup\varphi$. This is a global version of \cite{Ca}*{Theorem 1} with an explicit $\epsilon(p)$. For the interior estimate, Wang shows in \cite{Wa} that for every $p>1$ there is a function $f$, bounded between two positive constants which depend on $p$, for which the solution is not in $W^{2,p}_{loc}$.
\end{remark}

\begin{remark}\label{rem:threshold}
The proof of Theorem \ref{thm:near} uses in an essential way that the threshold $\epsilon(p,n)$ in Theorem \ref{thm:small} $(1)$ does not depend on $(M,\omega)$. Indeed, the metric $\omega_{\psi}$ depends on $k$, and $k$ is chosen in terms of the threshold. With a threshold which depends on the metric, as in \cite{CX}*{Corollary 1.1}, the argument would be circular.

The hypothesis of Theorem \ref{thm:near} is satisfied if there is $r_0>0$ such that the oscillation of $F$ on every ball of radius $r_0$ is at most $\frac{1}{3}\epsilon(p,n)$. Indeed, let $\{\kappa_i\}$ be a partition of unity which is subordinate to a finite cover of $M$ by balls of radius $r_0$, let $a_i$ be the mean value of $F$ on the $i$-th ball, and let $F_1=\sum_i\kappa_ia_i$. Then $|F-F_1|\leq\sum_i\kappa_i|F-a_i|\leq\frac{1}{3}\epsilon(p,n)$.
\end{remark}

\section{The Dini condition}\label{sect:dini}

In this section we prove Theorem \ref{thm:c11}, and we bound the $L^p$ norms of the trace for moduli which do not satisfy \eqref{eq:dini} (Proposition \ref{prop:growth}). By Lemma \ref{lem:close}, for the flow $\Phi_T$ the integrals of $\nu^p$ at the times $0$ and $T$ are comparable as long as $p\,\varpi(\sqrt{T})$ and $p^2\sqrt{T}$ are small. We combine this with a bound for the supremum of the trace at time $T$ by the integrals of $\nu^p$ at the times in $[\frac{T}{2},T]$ (Lemma \ref{lem:moser}). Its proof is a parabolic Moser iteration as in the proof of \cite{LWZ}*{Proposition 3.12}. Note that in \cite{LWZ} this iteration uses the Sobolev inequality of Guo, Phong, Song and Sturm for the metrics $\omega_{\Phi}$ (\cite{GPSS}, c.f. \cite{LWZ}*{(2.5)}). Here we only use the Sobolev inequality of $\omega$ (c.f. the proof of \cite{LWZ}*{Lemma 3.5}, where it is used for the elliptic equation): there is a constant $C_S$, which depends only on $(M,\omega)$, such that for every smooth function $\zeta$ on $M$,
\begin{equation}\label{eq:sobolev}
\Big(\int_M|\zeta|^{\frac{2n}{n-1}}d\mu\Big)^{\frac{n-1}{n}}\leq C_S\int_M\big(|\nabla\zeta|^2+\zeta^2\big)\,d\mu.
\end{equation}
Since $|\nabla\zeta|^2\leq\nu|\nabla\zeta|_{\Phi}^2$, this costs one power of $\nu$ in each step of the iteration, and the exponent $p$ is replaced by $p-n$ in \eqref{eq:moser}. This is harmless for our purpose.

We first prove an energy inequality for the integrals of $\nu^r$, c.f. \cite{LWZ}*{Lemma 3.13}, where the weight $e^{U^2}$ is used in place of $1+U^2$. Note that Proposition \ref{prop:Lp} cannot be used for this, since the exponents $r$ which appear in the iteration are not bounded in terms of $\varpi(\sqrt{T})$.

\begin{lemma}\label{lem:energy}
Under the assumptions of Proposition \ref{prop:pointwise}, let $0<T\leq1$ with $C_h\varpi(\sqrt{T})\leq\frac{1}{18}$, and let $\Phi=\Phi_T$. For a real number $r\geq2$ let
\[\tilde{Y}_r(t)=\int_M(1+U^2)\,\nu^r\,d\mu_{\Phi},\quad D_r(t)=\int_M\nu^{r-2}|\nabla\nu|_{\Phi}^2\,d\mu_{\Phi}.\]
Then
\begin{equation}\label{eq:energy}
\tilde{Y}_r'+\frac{r^2}{2}D_r\leq\frac{C_1r}{T}\,\tilde{Y}_r\quad\text{for }\tfrac{T}{2}\leq t\leq T,
\end{equation}
where $C_1$ depends only on $(M,\omega)$, $\Lambda$ and $\varpi$, and not on $r$.
\end{lemma}

\begin{proof}
Let $\hat{F}=P_TF$ and $U=\partial_t\Phi$. By Lemmas \ref{lem:heat} and \ref{lem:flow}, $|U|\leq\epsilon=C_h\varpi(\sqrt{T})\leq\frac{1}{18}$. In this proof, all integrals over $M$ are taken with respect to $d\mu_{\Phi}$, and $E_r=\int_M\nu^r|\nabla U|_{\Phi}^2$. As in Step 2 of the proof of Proposition \ref{prop:Lp}, with $\lambda=1$ and with $r$ in place of $p$,
\[\tilde{Y}_r'=\int_M(1+2U+U^2)\,\nu^r\Delta_{\Phi} U+r\int_M(1+U^2)\,\nu^{r-1}\Delta U.\]
In the second integral we now use \eqref{eq:yau}: since $\Delta U=\Delta\log f-\Delta\hat{F}$, we have $\Delta U=\Delta_{\Phi} \nu-\mathcal{G}-\mathcal{E}-\Delta\hat{F}$. We integrate by parts with \eqref{eq:parts} in the terms which contain $\Delta_{\Phi} U$ and $\Delta_{\Phi} \nu$. This gives
\begin{align*}
\tilde{Y}_r'={}&-r(r-1)\int_M(1+U^2)\nu^{r-2}|\nabla\nu|_{\Phi}^2-r\int_M(1+U^2)\nu^{r-1}\big(\mathcal{G}+\mathcal{E}+\Delta\hat{F}\big)\\
&-\int_M(2+2U)\nu^r|\nabla U|_{\Phi}^2-r\int_M(1+4U+U^2)\nu^{r-1}\langle\nabla\nu,\nabla U\rangle_{\Phi}.
\end{align*}
Since $\mathcal{G}\geq\nu^{-1}|\nabla\nu|_{\Phi}^2$, the first term and the term which contains $\mathcal{G}$ are together at most $-r^2D_r$. Since $|U|\leq\frac{1}{18}$, we have $|1+4U+U^2|\leq\frac{5}{4}$ and $2+2U\geq\frac{17}{9}$, and $\frac{5}{4}r(D_rE_r)^{1/2}\leq\frac{r^2}{2}D_r+\frac{25}{32}E_r$, where $\frac{25}{32}\leq\frac{17}{9}$. Moreover, $\mathcal{E}\geq-B_0\nu q$, and $\nu\geq c_0=ne^{-(\Lambda+1)/n}$ as in the proof of Lemma \ref{lem:close}. Therefore
\[\tilde{Y}_r'+\frac{r^2}{2}D_r\leq r\Big(B_0\sup_Mq+c_0^{-1}\sup_M|\Delta\hat{F}|\Big)\tilde{Y}_r.\]
As in the proof of Lemma \ref{lem:close}, $q\leq Q\,t^{-1/2}$ at time $t\in(0,T]$, and $\sup|\Delta\hat{F}|\leq C_h\varpi(\sqrt{T})/T$ by Lemma \ref{lem:heat}. Since $t\geq\frac{T}{2}$ and $T\leq1$, this proves \eqref{eq:energy}.
\end{proof}

\begin{lemma}\label{lem:moser}
Under the assumptions of Lemma \ref{lem:energy}, let $p>n$ and $Y_p(t)=\int_M\nu^p\,d\mu_{\Phi}$. Then
\begin{equation}\label{eq:moser}
\sup_M\tr_{\omega}\omega_{\Phi_T(T)}\leq\Big(\frac{C_Mp}{T}\Big)^{\frac{n+1}{p-n}}\Big(\sup_{T/2\leq t\leq T}Y_p(t)\Big)^{\frac{1}{p-n}},
\end{equation}
where $C_M\geq1$ depends only on $(M,\omega)$, $\Lambda$ and $\varpi$.
\end{lemma}

\begin{proof}
We use the notation of Lemma \ref{lem:energy} and of its proof. In this proof, $C_i$ denote constants which depend only on $(M,\omega)$, $\Lambda$ and $\varpi$, and all integrals over $M$ for which no measure is written are taken with respect to $d\mu_{\Phi}$.

\emph{Step 1: one step of the iteration.} Let $r\geq2$, let $\frac{T}{2}\leq a<b\leq T$ and $\tau(t)=\min\{1,\frac{t-a}{b-a}\}$. By \eqref{eq:energy}, $(\tau\tilde{Y}_r)'+\frac{r^2}{2}\tau D_r\leq B\,\tilde{Y}_r$ on $[a,T]$ for $t\neq b$, where $B=\frac{1}{b-a}+\frac{C_1r}{T}$. We integrate from $a$ to $s\in[b,T]$. Since $\int_M\nu^r\leq\tilde{Y}_r\leq2\int_M\nu^r$, we get
\begin{equation}\label{eq:cutoff}
\sup_{b\leq t\leq T}\int_M\nu^r\leq A,\quad\frac{r^2}{4}\int_b^TD_r\,dt\leq\frac{A}{2},\quad\text{where }A=2B\int_a^T\!\!\int_M\nu^r\,dt.
\end{equation}
Moreover, $\int_b^T\!\int_M\nu^r\,dt\leq\frac{A}{4}$, since $B\geq\frac{1}{b-a}\geq2$. We apply \eqref{eq:sobolev} to $\zeta=\nu^{(r-1)/2}$. By \eqref{eq:algebra},
\[|\nabla\zeta|^2=\frac{(r-1)^2}{4}\,\nu^{r-3}|\nabla\nu|^2\leq\frac{r^2}{4}\,\nu^{r-2}|\nabla\nu|_{\Phi}^2.\]
Let $c_1=e^{\Lambda+1}$, so that $c_1^{-1}d\mu\leq d\mu_{\Phi}\leq c_1\,d\mu$. Since $\nu^{r-1}\leq c_0^{-1}\nu^r$, we get, at every time $t\in[b,T]$,
\[\Big(\int_M\nu^{\frac{(r-1)n}{n-1}}d\mu\Big)^{\frac{n-1}{n}}\leq C_S\,c_1\Big(\frac{r^2}{4}D_r+c_0^{-1}\int_M\nu^r\Big).\]
Let $\kappa=1+\frac{1}{n}$. Since $\kappa r-1=(r-1)+\frac{r}{n}$, the H\"older inequality with the exponents $\frac{n}{n-1}$ and $n$ gives
\[\int_M\nu^{\kappa r-1}\leq c_1\int_M\nu^{\kappa r-1}d\mu\leq c_1\Big(\int_M\nu^{\frac{(r-1)n}{n-1}}d\mu\Big)^{\frac{n-1}{n}}\Big(c_1\int_M\nu^r\Big)^{\frac{1}{n}}.\]
We integrate over $[b,T]$. By \eqref{eq:cutoff}, and since $2B\leq2(1+C_1)\,r\,(\frac{1}{b-a}+\frac{1}{T})$,
\begin{equation}\label{eq:moserstep}
\int_b^T\!\!\int_M\nu^{\kappa r-1}\,dt\leq C_2A^{\kappa},\quad A\leq2(1+C_1)\,r\Big(\frac{1}{b-a}+\frac{1}{T}\Big)\int_a^T\!\!\int_M\nu^r\,dt,
\end{equation}
where $C_2=\max\{1,C_S\,c_1^3(1+c_0^{-1})\}$.

\emph{Step 2: the iteration.} Let $r_0=p$ and $r_{j+1}=\kappa r_j-1$ for $j\geq0$. Then $r_j=n+\kappa^j(p-n)$. Since $p>n$, the sequence $r_j$ is increasing and unbounded, and $r_j\leq\kappa^jp$. Let $a_j=T(\frac{3}{4}-2^{-j-2})$, so that $a_0=\frac{T}{2}$, $a_j<\frac{3T}{4}$ and $a_{j+1}-a_j=2^{-j-3}T$, and let
\[ I_j=\int_{a_j}^T\!\!\int_M\nu^{r_j}\,dt.\]
By \eqref{eq:moserstep} with $r=r_j$, $a=a_j$ and $b=a_{j+1}$,
\[ I_{j+1}\leq C_2\Big(\frac{C_3(2\kappa)^jp}{T}\, I_j\Big)^{\kappa},\quad\text{where }C_3=32(1+C_1).\]
Hence
\[\kappa^{-j-1}\log I_{j+1}\leq\kappa^{-j}\log I_j+\kappa^{-j}\Big(\log\frac{C_3p}{T}+j\log(2\kappa)\Big)+\kappa^{-j-1}\log C_2.\]
We have $\sum_{j\geq0}\kappa^{-j}=n+1$, $\sum_{j\geq0}j\kappa^{-j}=n(n+1)$ and $\sum_{j\geq0}\kappa^{-j-1}=n$, and the terms $\log\frac{C_3p}{T}$, $\log(2\kappa)$ and $\log C_2$ are non-negative. Therefore, for every $j\geq0$,
\[\kappa^{-j}\log I_j\leq\log I_0+(n+1)\log\frac{C_Mp}{T},\quad\text{where }C_M=C_3(2\kappa)^nC_2.\]
Since $\kappa^j/r_j\to\frac{1}{p-n}$ as $j\to\infty$, we get
\[\limsup_{j\to\infty} I_j^{1/r_j}\leq\Big(\frac{C_Mp}{T}\Big)^{\frac{n+1}{p-n}} I_0^{\frac{1}{p-n}}.\]
Since $\nu$ is continuous and $M\times[\frac{3T}{4},T]$ is contained in $M\times[a_j,T]$ for every $j$, the left-hand side is at least $\sup_{M\times[3T/4,T]}\nu$. Finally, $ I_0\leq T\sup_{[T/2,T]}Y_p\leq\sup_{[T/2,T]}Y_p$, which gives \eqref{eq:moser}.
\end{proof}

\begin{proof}[Proof of Theorem \ref{thm:c11}]
Suppose first that $F$ is smooth. In this proof, $C_i$ and $c_i$ denote positive constants which depend only on $(M,\omega)$, $\Lambda$ and $\varpi$. For $p\geq2$ let
\[m_p=\Big(\int_M(\tr_{\omega}\omega_{\varphi})^p\,d\mu_{\varphi}\Big)^{1/p}.\]
Since $\int_Md\mu_{\varphi}=1$, $m_p$ is non-decreasing in $p$, and $m_p\to\sup_M\tr_{\omega}\omega_{\varphi}$ as $p\to\infty$.

\emph{Step 1: the scales.} Let $C_a$ be the constant of Lemma \ref{lem:close}, and let
\[c_2=\min\Big\{\frac{1}{18C_h},\frac{1}{\sqrt{32C_a}}\Big\},\quad c_3=\frac{1}{32C_a}.\]
For $p\geq2$ let
\[\rho_p=\sup\{r\in(0,1]:\varpi(r)\leq c_2/p\},\quad T_p=\min\big\{\rho_p^2,\,c_3^2\,p^{-4}\big\}.\]
Since $\varpi$ is continuous and non-decreasing with $\varpi(0)=0$, we have $\rho_p>0$ and $\varpi(r)\leq c_2/p$ for $0\leq r\leq\rho_p$. Hence $0<T_p\leq1$, $p\,\varpi(\sqrt{T_p})\leq c_2$ and $p^2\sqrt{T_p}\leq c_3$. Hence \eqref{eq:scaleT} holds for $T=T_p$ with the exponent $2p$, and therefore also with the exponent $p$, and $C_h\varpi(\sqrt{T_p})\leq\frac{1}{18}$.

\emph{Step 2: from $p$ to $2p$.} Let $p\geq2n$, let $T=T_p$ and $\Phi=\Phi_T$, and let $S=\sup_M\tr_{\omega}\omega_{\Phi(T)}$. Note that $\int_M\nu^r\,d\mu_{\Phi}=m_r^r$ at $t=0$, for every $r\geq2$. By \eqref{eq:close} with the exponent $p$ and Lemma \ref{lem:moser},
\[S\leq\Big(\frac{C_Mp}{T}\Big)^{\frac{n+1}{p-n}}\Big(\frac{4}{3}\,m_p^p\Big)^{\frac{1}{p-n}},\]
and by \eqref{eq:close} with the exponent $2p$, we have $m_{2p}^{2p}\leq\frac{3}{2}\int_M\nu^{2p}\,d\mu_{\Phi}$ at $t=T$, hence $m_{2p}^{2p}\leq\frac{3}{2}S^{2p}$. Since $p\geq2n$, we have $\frac{1}{p-n}\leq\frac{2}{p}$. Therefore
\begin{equation}\label{eq:doubling}
\log m_{2p}\leq\frac{p}{p-n}\log m_p+\frac{2(n+1)}{p}\log\frac{C_4\,p}{T_p},\quad\text{where }C_4=2C_M.
\end{equation}

\emph{Step 3: the iteration.} Let $p_j=2^{j+1}n$ and $\ell_j=\log m_{p_j}$ for $j\geq0$. Note that $\ell_j>0$. Indeed, by \eqref{eq:algebra} and the inequality of Jensen, $m_p\geq\int_M\tr_{\omega}\omega_{\varphi}\,d\mu_{\varphi}\geq n\int_Me^{(1+\frac{1}{n})F}d\mu\geq n$. We have $\frac{p_j}{p_j-n}\leq\exp(\frac{2n}{p_j})$ and $\sum_{j\geq0}\frac{2n}{p_j}=2$, and the last term in \eqref{eq:doubling} is non-negative. Therefore \eqref{eq:doubling} with $p=p_j$ gives, for every $J\geq0$,
\begin{equation}\label{eq:iter}
\ell_J\leq e^2\Big(\ell_0+2(n+1)\sum_{j=0}^{J-1}\frac{1}{p_j}\log\frac{C_4\,p_j}{T_{p_j}}\Big).
\end{equation}
By the definition of $T_p$, we have $\log\frac{1}{T_p}\leq2\log\frac{1}{\rho_p}+\log\frac{p^4}{c_3^2}$, and the series $\sum_j\frac{1}{p_j}\log\frac{C_4\,p_j^5}{c_3^2}$ converges. Let $x_j=\log\frac{1}{\rho_{p_j}}$. Then $0\leq x_j\leq x_{j+1}$, and $\varpi(r)>c_2/p_{j+1}$ for $\rho_{p_{j+1}}<r\leq1$. Hence
\[\frac{c_2}{p_{j+1}}\,(x_{j+1}-x_j)\leq\int_{\rho_{p_{j+1}}}^{\rho_{p_j}}\varpi(r)\,\frac{dr}{r}.\]
Since $\sum_{j\geq i}\frac{1}{p_j}=\frac{2}{p_i}$, we get, for every $J\geq0$,
\begin{equation}\label{eq:abel}
\sum_{j=0}^J\frac{x_j}{p_j}\leq\frac{2x_0}{p_0}+\sum_{i=1}^J\frac{2(x_i-x_{i-1})}{p_i}\leq\frac{2x_0}{p_0}+\frac{2}{c_2}\int_{\rho_{p_J}}^1\varpi(r)\,\frac{dr}{r}.
\end{equation}
By \eqref{eq:dini}, the right-hand side of \eqref{eq:abel} is bounded independently of $J$. By the proof of Theorem \ref{thm:w2p}, $m_{p_0}\leq C$. Therefore \eqref{eq:iter} gives $\ell_J\leq C_5$ for every $J$, and
\[\sup_M\tr_{\omega}\omega_{\varphi}=\lim_{J\to\infty}m_{p_J}\leq e^{C_5}.\]
We conclude as in the proof of Proposition \ref{prop:sqrt}, both for smooth $F$ and in general: the functions $F_k$ of Lemma \ref{lem:heat} have the common modulus of continuity $(2C_h+1)e^{2\Lambda}\varpi$, which satisfies \eqref{eq:dini}.
\end{proof}

The proof of Theorem \ref{thm:c11} does not use \eqref{eq:dini} before the last lines. For an arbitrary modulus of continuity it gives the following bounds, in which the dependence on $p$ is explicit.

\begin{proposition}\label{prop:growth}
Suppose that $F$ is continuous. Let $\Lambda\geq\|F\|_{\infty}$ and let $\varpi\neq0$ be a concave modulus of continuity of $F$. Then there are positive constants $c$ and $C$, which depend only on $(M,\omega)$, $\Lambda$ and $\varpi$, such that for every $p\geq2$,
\[\|\tr_{\omega}\omega_{\varphi}\|_{L^p(M)}\leq C\exp\Big(C\int_{\rho(2p)}^1\varpi(r)\,\frac{dr}{r}\Big),\]
where $\rho(p)=\sup\{r\in(0,1]:\varpi(r)\leq c/p\}$. In particular, if $\varpi(r)=K(\log\frac{1}{r})^{-s}$ for small $r$, with $0<s\leq1$, then for every $p\geq2$,
\[\|\tr_{\omega}\omega_{\varphi}\|_{L^p(M)}\leq C\exp\big(C\,p^{\frac{1}{s}-1}\big)\quad\text{if }0<s<1,\quad\|\tr_{\omega}\omega_{\varphi}\|_{L^p(M)}\leq C\,p^C\quad\text{if }s=1,\]
where $C$ does not depend on $p$.
\end{proposition}

\begin{proof}
Suppose first that $F$ is smooth. We use the notation of the proof of Theorem \ref{thm:c11}. By \eqref{eq:iter}, \eqref{eq:abel} and the bound for $\log\frac{1}{T_p}$, we have
\[m_{p_J}\leq C\exp\Big(C\int_{\rho_{p_J}}^1\varpi(r)\,\frac{dr}{r}\Big)\quad\text{for }J\geq0,\]
where $C$ depends only on $(M,\omega)$, $\Lambda$ and $\varpi$. Let $p\geq2$. If $p\leq p_0$, then $m_p\leq m_{p_0}\leq C$. Otherwise, let $J\geq1$ be the integer with $p_{J-1}<p\leq p_J$. Then $m_p\leq m_{p_J}$, and $p_J<2p$, hence $\rho_{p_J}\geq\rho_{2p}$. Since $d\mu\leq e^{\Lambda} d\mu_{\varphi}$, we get the estimate with $c=c_2$.

In general, let $F_k$ be the functions of Lemma \ref{lem:heat}. They have the common modulus of continuity $A\varpi$, where $A=(2C_h+1)e^{2\Lambda}$. Let $c_2$ be the constant of the proof of Theorem \ref{thm:c11} for the modulus $A\varpi$. Since $A\varpi(r)\leq c_2/p$ if and only if $\varpi(r)\leq c/p$ with $c=c_2/A$, the first part of the proof gives the estimate for the solutions $\varphi_k$, with constants which do not depend on $k$ and $p$. The estimate for $\varphi$ follows as in the proof of Theorem \ref{thm:w2p}.

Suppose that $\varpi(r)=K(\log\frac{1}{r})^{-s}$ for small $r$. Then $\log\frac{1}{\rho(p)}=(Kp/c)^{1/s}$ for large $p$. Hence $\int_{\rho(2p)}^1\varpi(r)\frac{dr}{r}$ is at most $C(1+p^{\frac{1}{s}-1})$ if $s<1$, and at most $C(1+\log p)$ if $s=1$.
\end{proof}

By \cite{MS}*{Theorem 1.2}, there is no such bound with $p=\infty$ if $\varpi$ does not satisfy \eqref{eq:dini}. Note also that the sum in \eqref{eq:iter} is bounded independently of $J$ only if \eqref{eq:dini} holds. Indeed, $\log\frac{1}{T_p}\geq2\log\frac{1}{\rho_p}$, and $\varpi(r)\leq c_2/p_j$ for $r\leq\rho_{p_j}$. Hence
\[\int_{\rho_{p_{j+1}}}^{\rho_{p_j}}\varpi(r)\,\frac{dr}{r}\leq\frac{c_2}{p_j}\,(x_{j+1}-x_j)\leq\frac{2c_2\,x_{j+1}}{p_{j+1}}\quad\text{for }j\geq0,\]
and the sum of the left-hand sides is $\int_0^{\rho_{p_0}}\varpi(r)\frac{dr}{r}$, since $\rho_{p_j}\to0$ as $j\to\infty$ unless $\varpi=0$.

\begin{remark}\label{rem:maxprinciple}
In the proof of Proposition \ref{prop:pointwise}, the factor $\exp(C\varpi(\sqrt{T})^{1/2})$ at each scale comes from the choice of $\eta$ in \eqref{eq:comparison}: the lower bound for $\sum_ih(\mu_i)$ is quadratic in $a-1$ if the quotient $a$ of the traces is close to $1$, which gives the terms $\frac{\bar{u}}{\eta T}$ and $\frac{\theta}{\eta}$ with a negative power of $\eta$. This is the reason for the condition \eqref{eq:sqrtdini} in Proposition \ref{prop:sqrt}. In this section the scales are compared through the $L^p$ norms of $\tr_{\omega}\omega_{\varphi}$, where the error is of second order in $\varpi$ by Lemma \ref{lem:close}, and the exponent $p$ is doubled from one scale to the next, instead of the passage from $T$ to $T/4$.
\end{remark}

\section{Bounded right-hand sides}\label{sect:bounded}

In this section $F$ is only bounded. We prove a $C^{1,\beta}$ estimate for small $\sup|F|$, and we give examples which show that $\sup|F|$ has to be small in this estimate and in Theorem \ref{thm:small}.

\begin{remark}\label{rem:c1beta}
By Theorem \ref{thm:small} $(1)$ and the Sobolev embedding, for every $\beta<1$ there is $\epsilon(\beta,n)>0$ such that $\sup|F|\leq\epsilon(\beta,n)$ implies $\varphi\in C^{1,\beta}(M)$, with an estimate which depends only on $(M,\omega)$ and $\beta$. The proof of Lemma \ref{lem:smalltrace} only uses the maximum principle and the $C^0$ estimate of Yau, and it does not require $\epsilon$ to depend on $n$. It gives the following.
\end{remark}

\begin{proposition}\label{prop:c1small}
Suppose that $\sup_M|F|\leq\epsilon<\frac{\log2}{81}$, and let $b=b(\epsilon)<1$ be as in Lemma \ref{lem:smalltrace}. Then $\varphi\in C^{1,\beta}(M)$ for every $0<\beta<\frac{1-b}{1+b}$, and $\|\varphi\|_{C^{1,\beta}(M)}\leq C$, where $C$ depends only on $(M,\omega)$, $\epsilon$ and $\beta$.
\end{proposition}

\begin{proof}
We may assume that $\epsilon>0$. Suppose first that $F$ is smooth, and let $\Phi$ be the solution of \eqref{eq:MAheat} with $\hat{F}=0$ and $\Phi(0)=\varphi$. By Lemma \ref{lem:flow} $(1)$, $|\Phi(t)-\varphi|\leq t\,\epsilon$, and by \cite{Y}, $\sup|\varphi|\leq C_0$, where $C_0$ depends only on $(M,\omega)$, so that $\sup|\Phi(t)|\leq C_0+1$ for $0\leq t\leq1$. By Lemma \ref{lem:smalltrace}, $-n\leq\Delta\Phi(t)\leq Ct^{-b}$ for $0<t\leq1$. Hence, by the $L^p$ estimates for $\Delta$ and the Sobolev embedding, $\|\Phi(t)\|_{C^{1,\gamma}(M)}\leq C_{\gamma} t^{-b}$ for every $\gamma<1$. Therefore the functions $\Phi(t)$, $0<t\leq1$, approximate $\varphi$ in $C^0$ with error at most $t$, and their norm in $C^{1,\gamma}(M)$ is at most $C_{\gamma} t^{-b}$. In \cite{LWZ}*{Lemma 3.2}, Li, Wang and Zheng prove that these two properties imply a bound for $\varphi$ in $C^{1,\beta}(M)$, for every $\beta<\frac{1-b}{1+b}$. In general, let $F_k$ and $\varphi_k$ be as in the proof of Theorem \ref{thm:small}. Then $\sup|F_k|\leq\epsilon$, hence the functions $\varphi_k$ are bounded in $C^{1,\beta}(M)$, and $\varphi_k\to\varphi$ uniformly. Therefore the estimate holds for $\varphi$.
\end{proof}

\begin{remark}\label{rem:bounded}
The proof of Proposition \ref{prop:c1small} gives the following criterion for bounded right-hand sides. Let $F$ be smooth with $\sup|F|\leq\Lambda$, and let $\Phi$ be the solution of \eqref{eq:MAheat} with $\hat{F}=0$ and $\Phi(0)=\varphi$. Suppose that
\begin{equation}\label{eq:smoothing}
\sup_M\tr_{\omega}\omega_{\Phi(t)}\leq K_0\,t^{-\vartheta}\quad\text{for }0<t\leq1,
\end{equation}
where $0<\vartheta<1$. Then $\|\varphi\|_{C^{1,\beta}(M)}\leq C$ for every $\beta<\frac{1-\vartheta}{1+\vartheta}$, where $C$ depends only on $(M,\omega)$, $\Lambda$, $K_0$, $\vartheta$ and $\beta$. Indeed, $|\Phi(t)-\varphi|\leq t\Lambda$ by Lemma \ref{lem:flow} $(1)$, and the interpolation applies with $b=\vartheta$. Hence the question of Chen and Cheng whether $\varphi\in C^{1,\alpha}$ for bounded $F$ (\cite{CC}*{Conjecture 1.1}) has an affirmative answer if \eqref{eq:smoothing} holds for every smooth $F$ with $\sup|F|\leq\Lambda$, with some $\vartheta<1$ and $K_0$ which depend only on $(M,\omega)$ and $\Lambda$; the case of bounded $F$ then follows by the approximation in the proof of Proposition \ref{prop:c1small}. By Proposition \ref{prop:global} below, this is not the case for $n\geq3$ and large $\Lambda$. For $n=2$, the answer to the question of Chen and Cheng is affirmative by \cite{JLZ}*{Theorem 1.3}; we do not know whether \eqref{eq:smoothing} holds with some $\vartheta<1$ in this case. For densities in $L^p$, Hu and Zhou approximate the solution by a twisted K\"ahler--Ricci flow, and they combine a short-time estimate for the trace with interpolation (\cite{HZ}). By Lemma \ref{lem:smalltrace}, the estimate \eqref{eq:smoothing} holds for every $\Lambda$ with $\vartheta=b(\Lambda)$, where $K_0$ depends only on $(M,\omega)$ and $\Lambda$. This exponent is smaller than $1$ if and only if $\Lambda<\frac{\log2}{81}$, which is the condition in Proposition \ref{prop:c1small}, and the interpolation gives no bound for $\vartheta\geq1$. Note also that the conclusion of Remark \ref{rem:c1beta} does not hold for large $\sup|F|$. Indeed, by Proposition \ref{prop:global} $(1)$ for $n\geq3$ and $(3)$ for $n=2$, for every $\beta\in(0,1)$ there is a bounded function $F$ with $\varphi\notin C^{1,\beta}(M)$.
\end{remark}

The next two propositions concern right-hand sides which are only bounded. For positive numbers $\xi_1,\dots,\xi_n$ and $\lambda>0$, we denote by $\delta_{\lambda}$ the dilation
\[\delta_{\lambda}(z)=(\lambda^{\xi_1}z_1,\dots,\lambda^{\xi_n}z_n),\quad z\in\C^n,\]
and we denote by $B_1$ the unit ball of $\C^n$.

\begin{proposition}\label{prop:cone}
Let $\xi_1,\dots,\xi_n$ be positive numbers with $\sum_i\xi_i=n$, and put $\xi_{\max}=\max_i\xi_i$ and $\xi_{\min}=\min_i\xi_i$. For $z\in\C^n\setminus\{0\}$, let $r=r(z)$ be the positive solution of
\begin{equation}\label{eq:cone}
\sum_{i=1}^n|z_i|^2\,r^{-2\xi_i}=1,
\end{equation}
and let $u=r^2$ on $\C^n\setminus\{0\}$ and $u(0)=0$. Then
\begin{enumerate}
\item $u$ is continuous on $\C^n$ and smooth on $\C^n\setminus\{0\}$, $u\circ\delta_{\lambda}=\lambda^2u$ for $\lambda>0$, $\{u<1\}=B_1$, and $u\leq|z|^{2/\xi_{\max}}$ on $B_1$.
\item On $\C^n\setminus\{0\}$, the matrix $(u_{i\bar{j}})$ is positive definite, and
\[\det(u_{i\bar{j}})=S^{-(n+1)},\quad\text{where }S=\sum_i\xi_ip_i\ \text{ and }\ p_i=|z_i|^2r^{-2\xi_i}.\]
In particular, $\xi_{\max}^{-(n+1)}\leq\det(u_{i\bar{j}})\leq\xi_{\min}^{-(n+1)}$.
\item $u$ is plurisubharmonic on $\C^n$, and $(\ddbar u)^n=\det(u_{i\bar{j}})\,(\ddbar|z|^2)^n$ on $\C^n$ in the pluripotential sense.
\item $u=|z_i|^{2/\xi_i}$ on the $z_i$-axis. If $\xi_{\max}>2$, then $u$ is not Lipschitz continuous near $0$, and for $1\leq p<\infty$, $\nabla u\in L^p(B_1)$ if and only if $p<\frac{2n}{\xi_{\max}-2}$.
\item If $\xi_{\max}>1$ and $p\geq1$, then $u\in W^{2,p}(B_1)$ if and only if $p<\frac{n}{\xi_{\max}-1}$.
\item If $1<\xi_{\max}<2$, then $u\in C^{1,\beta}(B_1)$ for $\beta=\frac{2}{\xi_{\max}}-1$, and for no larger $\beta$.
\end{enumerate}
\end{proposition}

\begin{proof}
$(1)$ Let $z\neq0$. The function $\lambda\mapsto\sum_i|z_i|^2\lambda^{-2\xi_i}$ is smooth and strictly decreasing on $(0,\infty)$, it tends to $\infty$ as $\lambda\to0$ and to $0$ as $\lambda\to\infty$, and its value at $\lambda=1$ is $|z|^2$. Hence \eqref{eq:cone} has a unique solution $r(z)$, which is a smooth function of $z$ by the implicit function theorem, and $r(z)<1$ if and only if $|z|<1$. Since $\sum_i|\lambda^{\xi_i}z_i|^2(\lambda r)^{-2\xi_i}=\sum_i|z_i|^2r^{-2\xi_i}$, we have $r\circ\delta_{\lambda}=\lambda r$. If $0<|z|<1$, then $r<1$ and $r^{-2\xi_i}\leq r^{-2\xi_{\max}}$, so that \eqref{eq:cone} gives $1\leq|z|^2r^{-2\xi_{\max}}$, i.e. $u\leq|z|^{2/\xi_{\max}}$. In particular, $u$ is continuous at $0$.

$(2)$ Let $t=\log u$, so that \eqref{eq:cone} reads $\sum_k|z_k|^2e^{-\xi_kt}=1$, and put
\[q_i=z_ie^{-\xi_it/2},\quad p_i=|q_i|^2,\quad S=\sum_k\xi_kp_k,\quad S_2=\sum_k\xi_k^2p_k.\]
Note that $\sum_kp_k=1$, hence $\xi_{\min}\leq S\leq\xi_{\max}$. We denote by $t_i$ and $t_{\bar{j}}$ the derivatives of $t$ with respect to $z_i$ and $\bar{z}_j$. Differentiating \eqref{eq:cone} with respect to $z_i$, we get $\bar{z}_ie^{-\xi_it}-S\,t_i=0$, i.e.
\[t_i=\frac{\bar{z}_ie^{-\xi_it}}{S}=\frac{e^{-\xi_it/2}\,\bar{q}_i}{S},\quad t_{\bar{j}}=\frac{e^{-\xi_jt/2}\,q_j}{S}.\]
Moreover, $\partial_{\bar{z}_j}S=\xi_jz_je^{-\xi_jt}-S_2\,t_{\bar{j}}$. Differentiating the first formula for $t_i$ with respect to $\bar{z}_j$, we get
\[t_{i\bar{j}}=e^{-(\xi_i+\xi_j)t/2}\Big(\frac{\delta_{ij}}{S}-\frac{(\xi_i+\xi_j)\,\bar{q}_iq_j}{S^2}+\frac{S_2\,\bar{q}_iq_j}{S^3}\Big).\]
Since $u_{i\bar{j}}=e^t(t_{i\bar{j}}+t_it_{\bar{j}})$, this gives
\begin{equation}\label{eq:conehess}
u_{i\bar{j}}=\frac{e^t}{S}\,e^{-(\xi_i+\xi_j)t/2}\,H_{ij},\quad H_{ij}=\delta_{ij}+\Big(1-\xi_i-\xi_j+\frac{S_2}{S}\Big)\frac{\bar{q}_iq_j}{S}.
\end{equation}
Let $v\in\C^n$, and put $A=\sum_iv_i\bar{q}_i$ and $B=\sum_i\xi_iv_i\bar{q}_i$. Then
\[\sum_{i,j}H_{ij}v_i\bar{v}_j=|v|^2+\frac{1}{S}\Big(\Big(1+\frac{S_2}{S}\Big)|A|^2-2\,\mathrm{Re}(A\bar{B})\Big).\]
Let $e_1=(q_1,\dots,q_n)$, which is a unit vector, and let $\sigma\geq0$ with $\sigma^2=S_2-S^2$. Since $\sum_i\xi_i|q_i|^2=S$ and $\sum_i\xi_i^2|q_i|^2=S_2$, we have $(\xi_1q_1,\dots,\xi_nq_n)=Se_1+\sigma e_2$ for a unit vector $e_2$ which is orthogonal to $e_1$. We write $v=\kappa_1e_1+\kappa_2e_2+v'$, where $\kappa_1,\kappa_2\in\C$ and $v'$ is orthogonal to $e_1$ and $e_2$. Then $A=\kappa_1$ and $B=S\kappa_1+\sigma\kappa_2$, and we get
\[\sum_{i,j}H_{ij}v_i\bar{v}_j=|v'|^2+\Big|\kappa_2-\frac{\sigma}{S}\,\kappa_1\Big|^2+\frac{|\kappa_1|^2}{S}.\]
Hence $(H_{ij})$ is positive definite, and $\det(H_{ij})=S^{-1}$, since the map $(\kappa_1,\kappa_2)\mapsto(\kappa_1,\kappa_2-\frac{\sigma}{S}\kappa_1)$ has determinant one. By \eqref{eq:conehess}, $(u_{i\bar{j}})$ is positive definite, and since $\sum_i\xi_i=n$,
\[\det(u_{i\bar{j}})=\Big(\frac{e^t}{S}\Big)^n\,e^{-nt}\,\frac{1}{S}=S^{-(n+1)}.\]

$(3)$ By $(2)$, $u$ is plurisubharmonic on $\C^n\setminus\{0\}$. Since $u$ is continuous and $u\geq0=u(0)$, the restriction of $u$ to a complex line through $0$ satisfies the sub-mean value inequality at $0$. Hence $u$ is plurisubharmonic on $\C^n$. On $\C^n\setminus\{0\}$, where $u$ is smooth, we have $(\ddbar u)^n=\det(u_{i\bar{j}})(\ddbar|z|^2)^n$. Since the Monge--Amp\`ere measure of a locally bounded plurisubharmonic function does not charge pluripolar sets (\cite{BT}), this identity holds on $\C^n$.

$(4)$ and $(5)$. If $z_k=0$ for every $k\neq i$, then \eqref{eq:cone} gives $r=|z_i|^{1/\xi_i}$. Let $S^{2n-1}=\partial B_1$. By the proof of $(1)$, $r=1$ on $S^{2n-1}$ and $r\circ\delta_{\lambda}=\lambda r$. Hence the map $(\lambda,\zeta)\mapsto\delta_{\lambda}\zeta$ is a diffeomorphism from $(0,\infty)\times S^{2n-1}$ onto $\C^n\setminus\{0\}$, with $r(\delta_{\lambda}\zeta)=\lambda$, and it maps $(0,1)\times S^{2n-1}$ onto $B_1\setminus\{0\}$. The dilation $\delta_{\lambda}$ multiplies the Lebesgue measure by $\lambda^{2\sum_i\xi_i}=\lambda^{2n}$, and the radial component of $\frac{d}{d\lambda}\delta_{\lambda}\zeta$ at $\lambda=1$ is $\sum_i\xi_i|\zeta_i|^2$. Hence, in these coordinates, the Lebesgue measure is $\lambda^{2n-1}\big(\sum_i\xi_i|\zeta_i|^2\big)d\lambda\,d\varsigma(\zeta)$, where $\varsigma$ is the measure of the sphere. Therefore, if $g$ is a continuous function on $\C^n\setminus\{0\}$ which does not vanish identically and satisfies $g\circ\delta_{\lambda}=\lambda^mg$ for $\lambda>0$, then
\begin{equation}\label{eq:conepolar}
g\in L^p(B_1)\quad\text{if and only if}\quad mp+2n>0.
\end{equation}
Let $\partial_a$ and $\partial_b$ denote derivatives with respect to the real or the imaginary part of $z_i$ and of $z_j$, respectively. Differentiating $u\circ\delta_{\lambda}=\lambda^2u$, we get
\[(\partial_au)\circ\delta_{\lambda}=\lambda^{2-\xi_i}\,\partial_au,\quad(\partial_a\partial_bu)\circ\delta_{\lambda}=\lambda^{2-\xi_i-\xi_j}\,\partial_a\partial_bu.\]
Suppose that $\xi_{\max}>2$, and let $i$ be such that $\xi_i=\xi_{\max}$. Then $u=|z_i|^{2/\xi_i}$ on the $z_i$-axis, with $2/\xi_i<1$, hence $u$ is not Lipschitz continuous near $0$. The first derivatives of $u$ are homogeneous of degrees at least $2-\xi_{\max}$. The derivative of $u$ with respect to the real part of $z_i$ is homogeneous of degree $2-\xi_{\max}$, and it is equal to $\frac{2}{\xi_i}$ at the point $z_i=1$ of the $z_i$-axis. Hence \eqref{eq:conepolar} gives $(4)$; note that the gradient of $u$ in the sense of distributions on $B_1$ is given by the pointwise gradient on $B_1\setminus\{0\}$, since $u$ is bounded. Similarly, the second derivatives of $u$ are homogeneous of degrees at least $2-2\xi_{\max}$, and $u_{i\bar{i}}$ is positive by $(2)$ and homogeneous of degree $2-2\xi_{\max}$ if $\xi_i=\xi_{\max}$. Hence, by \eqref{eq:conepolar}, the second derivatives of $u$ on $B_1\setminus\{0\}$ belong to $L^p(B_1)$ if and only if $(2-2\xi_{\max})p+2n>0$. Moreover, the second derivatives of $u$ in the sense of distributions on $B_1$ are given by the pointwise derivatives on $B_1\setminus\{0\}$, as soon as these are integrable. Indeed, a first derivative $g$ of $u$ satisfies $|g|\leq Cr^{2-\xi_{\max}}$ on $B_1\setminus\{0\}$, and $\{|z|<\gamma\}\subset\{r<\gamma^{1/\xi_{\max}}\}$ for $0<\gamma<1$ by $(1)$. Hence the formula for the Lebesgue measure gives $\int_{\{|z|<\gamma\}}|g|\leq C\gamma^{(2n+2-\xi_{\max})/\xi_{\max}}$, which is $o(\gamma)$ as $\gamma\to0$, since $\xi_{\max}<n$. Therefore the origin does not contribute, by the usual argument with cut-off functions. Finally, $\nabla u\in L^p(B_1)$ if $p<\frac{n}{\xi_{\max}-1}$. Indeed, $\nabla u$ is bounded on $B_1\setminus\{0\}$ if $\xi_{\max}\leq2$, and for $\xi_{\max}>2$ this follows from $(4)$, since $\frac{n}{\xi_{\max}-1}<\frac{2n}{\xi_{\max}-2}$. This proves $(5)$.

$(6)$ Let $1<\xi_{\max}<2$ and $\beta=\frac{2}{\xi_{\max}}-1$. In this part of the proof, $C$ denotes a constant which depends only on $n$ and $\xi$. Let $g=\partial_au$ on $\C^n\setminus\{0\}$, where $\partial_a$ is as above, let $g(0)=0$, and let $m=2-\xi_i>0$. Since $g$ is homogeneous of degree $m$ and its derivatives are homogeneous of degrees at least $m-\xi_{\max}$, we have $|g|\leq Cr^m$ and $|\nabla g|\leq Cr^{m-\xi_{\max}}$ on $B_1\setminus\{0\}$. We claim that $g\in C^{0,\theta}(B_1)$, where $\theta=\min\{1,m/\xi_{\max}\}$. Let $z,z'\in B_1$ with $R=r(z)\geq r(z')$, and put $d=|z-z'|$ and $c_0=\frac{1}{2\sqrt{n}}$. If $d\geq c_0R^{\xi_{\max}}$, then $|g(z)-g(z')|\leq2CR^m\leq Cd^{m/\xi_{\max}}\leq Cd^{\theta}$. Suppose that $d<c_0R^{\xi_{\max}}$. By \eqref{eq:cone}, there is $k$ with $|z_k|\geq R^{\xi_k}/\sqrt{n}$. Since $R^{\xi_{\max}}\leq R^{\xi_k}$, every point $w$ of the segment $[z,z']$ satisfies $|w_k|\geq R^{\xi_k}/(2\sqrt{n})$. Let $\mu_0=(4n)^{1/(2\xi_{\min})}$. Then $\sum_j|w_j|^2(R/\mu_0)^{-2\xi_j}\geq\mu_0^{2\xi_k}/(4n)\geq1$, hence $r(w)\geq R/\mu_0$. Therefore $|\nabla g|\leq CR^{\min\{0,m-\xi_{\max}\}}$ on $[z,z']$, and
\[|g(z)-g(z')|\leq CR^{\min\{0,m-\xi_{\max}\}}\,d\leq Cd^{\theta},\]
where in the case $m<\xi_{\max}$ we used $d^{1-m/\xi_{\max}}\leq R^{\xi_{\max}-m}$. This proves the claim. Since $\theta\geq\beta$ for every $i$, the first derivatives of $u$ on $B_1\setminus\{0\}$ extend to functions in $C^{0,\beta}(B_1)$ which vanish at $0$. By $(1)$, $u\leq|z|^{1+\beta}$ on $B_1$, hence $u$ is differentiable at $0$ with $\nabla u(0)=0$. Therefore $u\in C^{1,\beta}(B_1)$. On the other hand, if $\xi_i=\xi_{\max}$, then the derivative of $u$ with respect to $|z_i|$ along the $z_i$-axis is $\frac{2}{\xi_i}|z_i|^{\beta}$. Hence $u\notin C^{1,\beta'}(B_1)$ for $\beta'>\beta$.
\end{proof}

Note that the conditions $\sum_i\xi_i=n$ and $\xi_{\max}>2$ require $n\geq3$. For instance, for $n=3$ and $\xi=(\frac{5}{2},\frac{1}{4},\frac{1}{4})$ we have $u=|z_1|^{4/5}$ on the $z_1$-axis.

\begin{proposition}\label{prop:global}
Let $x_0\in M$, and let $\xi_1,\dots,\xi_n$ and $u$ be as in Proposition \ref{prop:cone}. Then there are holomorphic coordinates $z$ centred at $x_0$, a smooth function $\rho$ near $x_0$ with $\ddbar\rho=\omega$, constants $A,s>0$, and a bounded function $F$ on $M$ with $\int_Me^F\omega^n=V$, which is smooth on $M\setminus\{x_0\}$, such that the solution $\varphi$ of \eqref{eq:MA} is smooth on $M\setminus\{x_0\}$ and
\[\varphi(z)=\frac{1}{A}\,u\Big(\frac{z}{s}\Big)-\rho(z)+c\quad\text{for }|z|\leq s,\]
where $c$ is a constant. In particular:
\begin{enumerate}
\item If $\xi_{\max}>2$, then $\varphi$ is not Lipschitz continuous, and $\nabla\varphi\notin L^p(M)$ for $p\geq\frac{2n}{\xi_{\max}-2}$. Moreover, there are smooth functions $F_k$ with $\sup|F_k|\leq\sup|F|$ and $\int_Me^{F_k}\omega^n=V$ whose solutions $\varphi_k$ satisfy $\|\nabla\varphi_k\|_{L^p(M)}\to\infty$ for every $p\geq\frac{2n}{\xi_{\max}-2}$; in particular, $\sup_M|\nabla\varphi_k|\to\infty$.
\item If $\xi_{\max}>1$ and $p\geq1$, then $\varphi\in W^{2,p}(M)$ if and only if $p<\frac{n}{\xi_{\max}-1}$.
\item If $1<\xi_{\max}<2$ and $0<\beta<1$, then $\varphi\in C^{1,\beta}(M)$ if and only if $\beta\leq\frac{2}{\xi_{\max}}-1$.
\end{enumerate}
\end{proposition}

\begin{proof}
We choose holomorphic coordinates $z$ centred at $x_0$ with $\omega(x_0)=\sqrt{-1}\sum_idz_i\wedge d\bar{z}_i$, and a smooth function $\rho_0$ near $x_0$ with $\ddbar\rho_0=\omega$. The Taylor polynomial of degree two of $\rho_0$ at $0$ is the sum of $|z|^2$ and of the real part of a holomorphic polynomial $a$. Let $\rho=\rho_0-\mathrm{Re}\,a$. Then $\ddbar\rho=\omega$ and $\rho=|z|^2+O(|z|^3)$, and we fix $s>0$ such that the coordinates are defined on $\{|z|<5s\}$ and
\[\tfrac{1}{2}|z|^2\leq\rho\leq2|z|^2\quad\text{for }|z|\leq4s.\]
Let $\tilde{u}(z)=u(z/s)$ and $c_u=\max_{|\zeta|\leq4}u(\zeta)$, and put
\[A=\frac{2c_u+4}{5s^2},\quad c_1=2As^2+1,\quad\tau=\tilde{u}+c_1-A\rho\quad\text{on }\{|z|\leq4s\}.\]
Then $\tau\geq1$ for $|z|\leq s$, since $\tilde{u}\geq0$ and $\rho\leq2s^2$ there, and $\tau\leq c_u+c_1-\frac{9}{2}As^2=-1$ for $3s\leq|z|\leq4s$. Let $\sigma$ be a smooth convex function on $\R$ with $0\leq\sigma'\leq1$, $\sigma=0$ on $(-\infty,-1]$ and $\sigma(\tau)=\tau$ for $\tau\geq1$. We define
\[\varphi_1=\frac{1}{A}\,\sigma(\tau)\quad\text{on }\{|z|<4s\},\quad\varphi_1=0\quad\text{on }M\setminus\{|z|<3s\}.\]
The two definitions agree on $\{3s\leq|z|<4s\}$. Hence $\varphi_1$ is continuous on $M$ and smooth on $M\setminus\{x_0\}$, and $\varphi_1=A^{-1}(\tilde{u}+c_1)-\rho$ for $|z|\leq s$. On $\{0<|z|<4s\}$, we have
\[A\,\omega_{\varphi_1}=\big(1-\sigma'(\tau)\big)A\,\omega+\sigma'(\tau)\,\ddbar\tilde{u}+\sigma''(\tau)\sqrt{-1}\,\partial\tau\wedge\bar{\partial}\tau,\]
which is positive by Proposition \ref{prop:cone} $(2)$. Therefore $\omega_{\varphi_1}$ is a smooth K\"ahler form on $M\setminus\{x_0\}$, and we put $F=\log(\omega_{\varphi_1}^n/\omega^n)$ there and $F(x_0)=0$. The function $F$ is smooth on $M\setminus\{x_0\}$, it vanishes outside $\{|z|<3s\}$, and for $0<|z|\leq s$,
\[e^F=A^{-n}s^{-2n}\det(u_{i\bar{j}})(z/s)\,\frac{(\ddbar|z|^2)^n}{\omega^n},\]
which is bounded from above and below by positive constants, by Proposition \ref{prop:cone} $(2)$. Hence $F$ is bounded. The function $\varphi_1$ is $\omega$-plurisubharmonic on $M\setminus\{x_0\}$, and $\varphi_1+\rho=A^{-1}(\tilde{u}+c_1)$ is plurisubharmonic near $x_0$ by Proposition \ref{prop:cone} $(3)$. Hence $\varphi_1$ is a continuous $\omega$-plurisubharmonic function on $M$, and $\omega_{\varphi_1}^n=e^F\omega^n$ on $M$ in the pluripotential sense, since this holds on $M\setminus\{x_0\}$ and the left-hand side does not charge $\{x_0\}$ (\cite{BT}).

We claim that $\int_Me^F\omega^n=V$. Let $\kappa$ be a smooth function on $[0,\infty)$ with $\kappa=0$ on $[0,1]$ and $\kappa=1$ on $[2,\infty)$, let $0<\gamma<\frac{1}{2}$, and let $W_{\gamma}=\{z:r(z/s)\leq2\gamma\}$, which is contained in $\{|z|<s\}$ by Proposition \ref{prop:cone} $(1)$. Let $\varphi_{\gamma}$ be the function which is equal to $\varphi_1$ on $M\setminus W_{\gamma}$ and to $A^{-1}(\tilde{u}_{\gamma}+c_1)-\rho$ on $\{|z|<s\}$, where
\[\tilde{u}_{\gamma}(z)=\kappa\big(r(z/s)/\gamma\big)\,\tilde{u}(z)=\gamma^2\,(\kappa(r)u)\big(\delta_{1/\gamma}(z/s)\big).\]
Then $\varphi_{\gamma}$ is smooth on $M$, hence $\int_M(\omega+\ddbar\varphi_{\gamma})^n=V$ by the theorem of Stokes. Since $\delta_{1/\gamma}$ is holomorphic, we have
\[\int_{W_{\gamma}}(\omega+\ddbar\varphi_{\gamma})^n=A^{-n}\int_{W_{\gamma}}(\ddbar\tilde{u}_{\gamma})^n=A^{-n}\gamma^{2n}\int_{\{r\leq2\}}\big(\ddbar(\kappa(r)u)\big)^n,\]
which tends to $0$ as $\gamma\to0$. Moreover, $\int_{W_{\gamma}}e^F\omega^n\to0$, since $F$ is bounded. Since $\omega+\ddbar\varphi_{\gamma}=\omega_{\varphi_1}$ on $M\setminus W_{\gamma}$, we get $\int_{M\setminus W_{\gamma}}e^F\omega^n\to V$, which proves the claim.

By the uniqueness of the solution of \eqref{eq:MA}, we have $\varphi=\varphi_1-\sup_M\varphi_1$. Since $\rho$ is smooth and $\varphi$ is smooth on $M\setminus\{x_0\}$, statements $(2)$ and $(3)$ and the first part of $(1)$ follow from Proposition \ref{prop:cone}. Let $F_k=\log P_{1/k}e^F$ be as in Lemma \ref{lem:heat} and let $\varphi_k$ be the corresponding solutions. As in the proof of Theorem \ref{thm:small}, $F_k$ is smooth, $\sup|F_k|\leq\sup|F|$, $\int_Me^{F_k}\omega^n=V$, and $\varphi_k\to\varphi$ uniformly. Let $p\geq\frac{2n}{\xi_{\max}-2}$. If $\|\nabla\varphi_k\|_{L^p(M)}$ were bounded along a subsequence, then a further subsequence of $\nabla\varphi_k$ would converge weakly in $L^p$, and since $\varphi_k\to\varphi$ uniformly, the limit would be $\nabla\varphi$, which does not belong to $L^p(M)$. This proves $(1)$.
\end{proof}

\begin{cor}\label{cor:examples}
The following holds on every compact K\"ahler manifold $(M,\omega)$ of dimension $n\geq2$.
\begin{enumerate}
\item Let $n\geq3$. For every $\alpha>\frac{2}{n}$ there is a bounded $F$ with $\varphi\notin C^{0,\alpha}(M)$, and for every $p>\frac{2n}{n-2}$ there is a bounded $F$ with $\nabla\varphi\notin L^p(M)$. Moreover, for every such $p$ there is $\Lambda>0$ such that $\|\nabla\varphi\|_{L^p(M)}$ is not bounded on the set of all smooth $F$ with $\sup|F|\leq\Lambda$, and hence $\sup|\nabla\varphi|$ is not bounded either.
\item For every $p>\frac{n}{n-1}$ there is a bounded $F$ with $\varphi\notin W^{2,p}(M)$.
\item Let $n=2$. For every $\beta\in(0,1)$ there is a bounded $F$ with $\varphi\in C^{1,\beta}(M)$ and $\varphi\notin C^{1,\beta'}(M)$ for $\beta'>\beta$. Hence a $C^{1,\alpha}$ estimate in terms of $(M,\omega)$ and $\Lambda\geq\|F\|_{\infty}$ can only hold with an exponent $\alpha$ which tends to $0$ as $\Lambda\to\infty$.
\item Let $\Lambda>0$, and suppose that \eqref{eq:smoothing} holds for every smooth $F$ with $\sup|F|\leq\Lambda$, with constants $K_0$ and $0<\vartheta<1$ which depend only on $(M,\omega)$ and $\Lambda$. If the function $F$ of Proposition \ref{prop:global} for weights with $1<\xi_{\max}<2$ satisfies $\sup|F|\leq\Lambda$, then $\vartheta\geq\xi_{\max}-1$. In particular, for $n=2$ such an exponent $\vartheta=\vartheta(\Lambda)$ tends to $1$ as $\Lambda\to\infty$.
\end{enumerate}
\end{cor}

\begin{proof}
$(1)$ The number $\xi_{\max}$ can be any number in $(2,n)$. Since $u=|z_i|^{2/\xi_i}$ on the $z_i$-axis, the first statement follows from Proposition \ref{prop:global}. The other statements follow from Proposition \ref{prop:global} $(1)$, since $\frac{2n}{\xi_{\max}-2}\to\frac{2n}{n-2}$ as $\xi_{\max}\to n$.

$(2)$ This follows from Proposition \ref{prop:global} $(2)$, since $\xi_{\max}$ can be arbitrarily close to $n$.

$(3)$ For $n=2$ and $\xi_{\max}=\frac{2}{1+\beta}\in(1,2)$, this follows from Proposition \ref{prop:global} $(3)$.

$(4)$ By Remark \ref{rem:bounded}, the solution for every bounded $F$ with $\sup|F|\leq\Lambda$ belongs to $C^{1,\beta}(M)$ for every $\beta<\frac{1-\vartheta}{1+\vartheta}$. Hence Proposition \ref{prop:global} $(3)$ gives $\frac{1-\vartheta}{1+\vartheta}\leq\frac{2}{\xi_{\max}}-1$, i.e. $\vartheta\geq\xi_{\max}-1$. For $n=2$, the number $\xi_{\max}$ can be arbitrarily close to $2$.
\end{proof}

\begin{remark}\label{rem:toricinv}
Suppose that a compact torus $\mathbb{T}$ acts on $M$ by holomorphic isometries of $\omega$, that $x_0$ is a fixed point, and that there are holomorphic coordinates $z$ centred at $x_0$ in which $\mathbb{T}$ acts by rotations of the coordinates $z_i$, and a $\mathbb{T}$-invariant function $\rho$ near $x_0$ with $\ddbar\rho=\omega$ and $\rho=|z|^2+O(|z|^3)$. Then the proof of Proposition \ref{prop:global} applies with these coordinates and this $\rho$. Since $u$ is invariant under the rotations of the coordinates, the functions $\varphi_1$, $F$ and $\varphi$ are $\mathbb{T}$-invariant. For instance, this is the case for $M=(\mathbb{P}^1)^n$ with the product of the Fubini--Study metrics, $\mathbb{T}=(S^1)^n$, the fixed point $z=0$ in the affine coordinates $z$, and $\rho=\sum_i\log(1+|z_i|^2)$, where the Fubini--Study metrics are normalized so that $\ddbar\rho=\omega$.
\end{remark}

\begin{remark}\label{rem:cc}
In \cite{CC}*{Conjecture 1.1}, Chen and Cheng ask whether there is a $C^{1,\alpha}$ estimate for $\varphi$ when $F$ is only bounded. In \cite{JLZ}*{Theorem 1.3}, Jin, Liu and Zhang prove that the answer is affirmative for $n=2$ and negative for $n\geq3$, and that for $n\geq3$ there is an estimate in $C^{0,2/n}(M)$, whose exponent is optimal. According to \cite{JLZ}, this estimate was also announced by McCleerey. Corollary \ref{cor:examples} $(1)$ gives another proof that the answer is negative for $n\geq3$, and by Corollary \ref{cor:examples} $(3)$, the exponent $\theta$ of \cite{JLZ}*{Theorem 1.3} for $n=2$ tends to $0$ as $\sup|F|$ tends to $\infty$. For small $\sup|F|$ there is a $C^{1,\beta}$ estimate in every dimension, by Proposition \ref{prop:c1small}. Note that in the examples the oscillation of $F$ at $x_0$ is $(n+1)\log(\xi_{\max}/\xi_{\min})$, so that $\sup|F|>\frac{n+1}{2}\log\frac{2(n-1)}{n-2}$ if $\xi_{\max}>2$. In \cite{CC}*{Theorem 1.1}, Chen and Cheng prove that $\nabla\varphi\in L^p$ for every $p<\infty$ if $F$ is continuous, with a bound which depends on the modulus of continuity of $F$, and that for $n=2$ this bound does not depend on the modulus of continuity. By Corollary \ref{cor:examples} $(1)$, the continuity of $F$ cannot be dropped in this theorem for $n\geq3$.

In \cite{CC}, it is observed that there is no interior gradient estimate for $n\geq3$, by the example
\[n^{2/n}\big(1+|z_1|^2+\dots+|z_{n-1}|^2\big)|z_n|^{2/n}\]
of He (\cite{He}), and that a global estimate has to use the compactness of $M$. This function is singular along the hyperplane $\{z_n=0\}$. The function $u$ of Proposition \ref{prop:cone} is singular only at the origin, and this is the reason why it can be glued into a compact manifold. Note that $u$ is homogeneous with respect to dilations with different weights in different directions, as are the examples of the type constructed by Wang for the real Monge--Amp\`ere equation (\cite{Wa}). For $n=2$, the function $u$ is the potential of the K\"ahler covering of the metric of Gauduchon and Ornea on diagonal Hopf surfaces (\cite{GO}*{Proposition 1}, as quoted in \cite{AZ}*{(3)}). In the real case such a function is convex, hence locally Lipschitz continuous, whereas a plurisubharmonic function can be equal to $|z_1|^{\gamma}$ on the $z_1$-axis for every $\gamma>0$. By Remark \ref{rem:toricinv}, on $\mathbb{P}^1\times\mathbb{P}^1$ the examples can be chosen torus-invariant.

The lower bound in Corollary \ref{cor:examples} $(4)$ is the rate of the self-similar solutions of the flow. Indeed, the equation $\partial_t\Psi=\log\det(\Psi_{i\bar{j}})$ on $\C^n$, which is the flow of Remark \ref{rem:bounded} for the flat metric and $\Psi=|z|^2+\Phi$, is invariant under $\Psi\mapsto\lambda^{-2}\Psi(\delta_{\lambda} z,\lambda^2t)$, since $\sum_i\xi_i=n$. A solution which is invariant under these maps satisfies $\Psi_{i\bar{i}}(0,t)=t^{-(\xi_i-1)}\Psi_{i\bar{i}}(0,1)$. We do not know whether such a solution with initial value $u$ exists.
\end{remark}

The following proposition shows that the dependence on $p$ of the threshold in Theorem \ref{thm:small} is optimal, up to a constant which depends on $n$.

\begin{proposition}\label{prop:sharpp}
Let $M=\C^n/\Gamma$ be a flat torus with $\omega=\ddbar|z|^2$. Then there are constants $C_n$ and $p_n$, which depend only on $n$, such that for every $p\geq p_n$ there is a bounded function $F$ on $M$ with $\int_Me^F\omega^n=V$ and $\sup|F|\leq C_n/p$ for which $\tr_{\omega}\omega_{\varphi}\notin L^p(M)$.
\end{proposition}

\begin{proof}
In this proof, $C_n'$ denotes constants which depend only on $n$. Let $0<\eta\leq\frac{1}{2}$ and $\xi=(1+\eta,1-\frac{\eta}{n-1},\dots,1-\frac{\eta}{n-1})$, and let $u_{\xi}$ be the function of Proposition \ref{prop:cone}. By the implicit function theorem, the solution $r$ of \eqref{eq:cone} is a smooth function of $(\xi,z)\in(0,\infty)^n\times(\C^n\setminus\{0\})$, and $r=|z|$ for $\xi=(1,\dots,1)$. Hence
\[\|u_{\xi}-|z|^2\|_{C^2(\{1\leq|z|\leq2\})}\leq C_n'\eta.\]
Let $\kappa$ be a smooth function of $|z|$ with $\kappa=1$ for $|z|\leq1$ and $\kappa=0$ for $|z|\geq2$, and let $\hat{u}=|z|^2+\kappa\,(u_{\xi}-|z|^2)$. Then there is $\eta_n\in(0,\frac{1}{2}]$, which depends only on $n$, such that for $\eta\leq\eta_n$ we have $\ddbar\hat{u}>0$ on $\C^n\setminus\{0\}$ and $|\log\det(\hat{u}_{i\bar{j}})|\leq C_n'\eta$; for $|z|\leq1$ this follows from Proposition \ref{prop:cone} $(2)$, since $|S-1|\leq\eta$. For small $s>0$, the function $\varphi_1(z)=s^2\hat{u}(z/s)-|z|^2$ has support in $\{|z|\leq2s\}$ and defines a function on $M$. As in the proof of Proposition \ref{prop:global}, $\varphi=\varphi_1-\sup\varphi_1$ is the solution of \eqref{eq:MA} for the function $F$ which is equal to $\log\det(\hat{u}_{i\bar{j}})(z/s)$ for $0<|z|\leq2s$ and to $0$ elsewhere, and $\sup|F|\leq C_n'\eta$. Since $\xi_{\max}=1+\eta$, the proof of Proposition \ref{prop:cone} $(5)$ gives $\tr_{\omega}\omega_{\varphi}\notin L^p(M)$ for $p\geq n/\eta$. With $\eta=n/p$, $p_n=n/\eta_n$ and $C_n=nC_n'$, this proves the proposition.
\end{proof}

On the other hand, Theorem \ref{thm:small} $(2)$ gives a bound for $\tr_{\omega}\omega_{\varphi}$ in $L^p$ if $\sup|F|\leq\frac{1}{9p}$, and this threshold does not depend on $n$. In the example above we have $F=-(n+1)\log S$ near the singular point, and $S=1+\eta$ on the $z_1$-axis, hence $\sup|F|\geq(n+1)\log(1+\frac{n}{p})$. Therefore the constant $C_n$ of this construction is at least of order $n^2$. We do not know the optimal dependence on $n$.

\end{document}